\documentclass[a4paper,11pt]{amsart}
\usepackage{amssymb}
\usepackage[margin=3cm]{geometry}
\usepackage{tikz}
\usepackage{hyperref}

\newtheorem{theorem}{Theorem}[section]
\newtheorem{proposition}[theorem]{Proposition}
\newtheorem{lemma}[theorem]{Lemma}
\newtheorem{corollary}[theorem]{Corollary}
\numberwithin{equation}{section}
\DeclareMathOperator{\lk}{lk}
\DeclareMathOperator{\st}{st}
\DeclareMathOperator{\rk}{rk}
\DeclareMathOperator{\Hom}{Hom}
\DeclareMathOperator{\Tor}{Tor}
\newcommand{\cO}{\mathcal O}
\newcommand{\cD}{\mathcal D}
\newcommand{\cE}{\mathcal E}
\newcommand{\cK}{\mathcal K}
\newcommand{\wideand}{\quad\text{ and }\quad}
\newcommand{\F}{\mathbb F}
\newcommand{\Q}{\mathbb Q}
\newcommand{\Z}{\mathbb Z}
\newcommand{\RZ}{\mathbb{R}\mathcal{Z}}
\newcommand{\RP}{\mathbb{R}\mathbb{P}}
\newcommand{\RDJ}{\mathbb{R}\mathrm{DJ}}
\newcommand{\join}{\mathbin{\ast}}
\newcommand{\basepoint}{\mathord{\ast}}

\title{Singer vanishing and Gal's conjecture}
\author{Suyoung Choi}
\address{Department of Mathematics, Ajou University, 206 Worldcup-ro, Yeongtong-gu, Suwon 16499, Republic of Korea}
\email{schoi@ajou.ac.kr}
\thanks{This work was supported by the National Research Foundation of Korea (NRF) grant funded by the Korea government (MSIT) (No.~\mbox{RS-2025-00521982}).}
\date{\today}

\begin{document}

\begin{abstract}
    We prove Singer vanishing for finite aspherical Poincar\'e duality complexes over $\F_2$ whose fundamental groups virtually embed in right-angled Artin groups.
    As an application, we prove Gal's conjecture by showing that every flag $\F_2$-homology sphere has nonnegative $\gamma$-numbers.
    Furthermore, in dimensions at least three, we show that $\gamma_2=0$ characterizes flag-stacked spheres, settling the Lutz--Nevo conjecture.
\end{abstract}
\maketitle

\section{Introduction}

The \emph{Singer conjecture} predicts that the $\ell^2$-Betti numbers of the universal cover of a closed aspherical $n$-manifold vanish outside degree $n/2$ (see~\cite[Chapter~11]{Luck2002book}).
We write $\F_2$ for the field with two elements.
\begin{theorem}[Singer vanishing]\label{thm:singer}
    Let $X$ be a finite connected aspherical simplicial complex that satisfies Poincar\'e duality of dimension $n$ over $\F_2$ with all local coefficients.
    If a subgroup of finite index in $\pi_1(X)$ embeds in a right-angled Artin group, then
    $$
        b^{(2)}_j(X)=b^{(2)}_j(X;\F_2)=0
    $$
    for all $j$ with $2j\ne n$.
\end{theorem}

Here $b^{(2)}_j(X)$ is the $j$th $\ell^2$-Betti number of the universal cover of $X$ with respect to~$\pi_1(X)$, and $b^{(2)}_j(X;\F_2)$ is its mod-two analogue in the sense of~\cite{Avramidi-Okun-Schreve2026}.
We recall these notions and the duality condition in Section~\ref{sec:singer}.
The inequality $b^{(2)}_j(X)\le b^{(2)}_j(X;\F_2)$ shows that the mod-two conclusion implies the ordinary one.
For every odd prime $p$, the mod-$p$ Singer conjecture fails in its homology growth formulation~\cite[Theorem~4]{Avramidi-Okun-Schreve2021}.
Every closed aspherical $n$-manifold has the homotopy type of a finite simplicial complex~\cite{West1977} and satisfies the required duality over $\F_2$.
Thus Theorem~\ref{thm:singer} proves the Singer conjecture for closed aspherical manifolds whose fundamental groups virtually embed in right-angled Artin groups.

We next describe the consequences of Theorem~\ref{thm:singer} for face numbers.
Let $R$ be $\Z$, $\Q$, or~$\F_2$.
An \emph{$R$-homology $(d-1)$-sphere} is a finite simplicial complex of dimension $d-1$ in which the link of each face $\sigma$, including the empty face, has the homology over $R$ of a sphere of dimension $d-1-|\sigma|$.
Here $|\sigma|$ denotes the number of vertices of $\sigma$, and we regard $\{\varnothing\}$ as the $(-1)$-sphere.
A \emph{simplicial sphere} is a triangulation of a topological sphere, and we use \emph{sphere} without qualification for a PL~sphere.

The \emph{$g$-theorem} characterizes the face numbers of simplicial polytopes~\cite{Billera-Lee1981,McMullen1971,Stanley1980} and extends to rational homology spheres~\cite{Adiprasito2018}.
In particular, the $h$-numbers $h_i$ of a rational homology sphere, defined as the coefficients of its $h$-polynomial (Section~\ref{sec:prelim}), are symmetric and unimodal.

A simplicial complex is \emph{flag} if every clique in its graph is a face.
By the Dehn--Sommerville relations, the $h$-polynomial of a homology $(d-1)$-sphere is symmetric and hence has a unique expansion in the basis $t^j(1+t)^{d-2j}$, $0\le j\le d/2$.
The coefficients are called the \emph{$\gamma$-numbers}~$\gamma_j$ of the sphere.
Each polynomial $t^j(1+t)^{d-2j}$ is symmetric and unimodal with center $d/2$, and so the $h$-numbers are unimodal if all the $\gamma$-numbers are nonnegative.
\emph{Gal's conjecture} asserts that all $\gamma$-numbers of a flag integral homology sphere are nonnegative~\cite[Conjecture~2.1.7]{Gal2005}.

The top $\gamma$-number of a flag integral homology $(2k-1)$-sphere~$K$ is $\gamma_k(K)=(-1)^kh_K(-1)$.
The Charney--Davis conjecture asserts that this number is nonnegative~\cite[Conjecture~D]{Charney-Davis1995}.
It was motivated by the Euler characteristic conjecture~\cite[Conjecture~0.1]{Davis-Okun2001}, which asserts that $(-1)^k\chi(M)\ge0$ for every closed aspherical $2k$-manifold~$M$.
Since $\chi(M)$ is the alternating sum of the $\ell^2$-Betti numbers of its universal cover, the Singer conjecture implies this sign condition.
For a finite flag complex $K$ of dimension $d-1$, the \emph{real moment-angle complex} $\RZ_K=(D^1,S^0)^K$ is a finite aspherical cube complex in which every vertex has link $K$.
If $K$ is a sphere, then $\RZ_K$ is a closed $d$-manifold (Section~\ref{sec:prelim}).
It has $2^{f_0(K)}$ vertices, where $f_0(K)$ is the number of vertices of $K$.
Counting each cube of dimension $i$ with weight $(-1/2)^i$ at each of its $2^i$ vertices gives
$$
    \chi(\RZ_K)=2^{f_0(K)}\sum_{\sigma\in K}\Bigl(-\frac12\Bigr)^{|\sigma|}=2^{f_0(K)-d}h_K(-1),
$$
where the sum includes the empty face.
For a flag $(2k-1)$-sphere $K$ the Euler characteristic conjecture for $\RZ_K$ is therefore equivalent to the Charney--Davis conjecture for~$K$.
The Singer conjecture for $\RZ_K$ was established for flag spheres $K$ of dimension at most three~\cite{Davis-Okun2001}.
For right-angled Coxeter groups associated to flag PL~spheres, the mod-two Singer conjecture was reduced in~\cite[Theorem~6.1]{Avramidi-Okun-Schreve2026b} to minimal flag triangulations of even-dimensional PL~spheres.
Gal's conjecture was previously known in dimensions at most four~\cite[Corollary~2.2.3]{Gal2005}.
Further background and special cases can be found in~\cite[Section~3.1]{Athanasiadis2018}.

For a flag $\F_2$-homology sphere $K$, the space $\RZ_K$ satisfies Poincar\'e duality over $\F_2$ (Lemma~\ref{lem:rz-duality}).
Its fundamental group embeds in a right-angled Artin group~\cite[Proposition~5(2)]{Linnell-Okun-Schick2012}.
To prove the next theorem, we apply Theorem~\ref{thm:singer} to $\RZ_{\lk_K(\sigma)}$ for every face~$\sigma$ of $K$, including the empty face.

\begin{theorem}[Gal's conjecture]\label{thm:gal}
    Let $K$ be a flag $\F_2$-homology $(d-1)$-sphere.
    Then $\gamma_j(K)\ge0$ for all $j$.
\end{theorem}

Applying the universal coefficient theorem to each face link shows that every integral homology sphere is an $\F_2$-homology sphere.
Thus Theorem~\ref{thm:gal} implies Gal's conjecture and applies in particular to every flag simplicial sphere.
It also implies the Charney--Davis conjecture for flag $\F_2$-homology spheres.

For simplicial spheres of dimension at least three, the classical \emph{lower bound theorem} gives $h_1\le h_2$, with equality if and only if the sphere is \emph{stacked}~\cite{Barnette1973PJM,Kalai1987}.
A stacked sphere is obtained from the boundary of a simplex by successive stellar subdivisions of facets (see~\cite{Choi-Kim2010}).
The inequality $\gamma_2\ge0$ provides a flag analogue of this theorem.

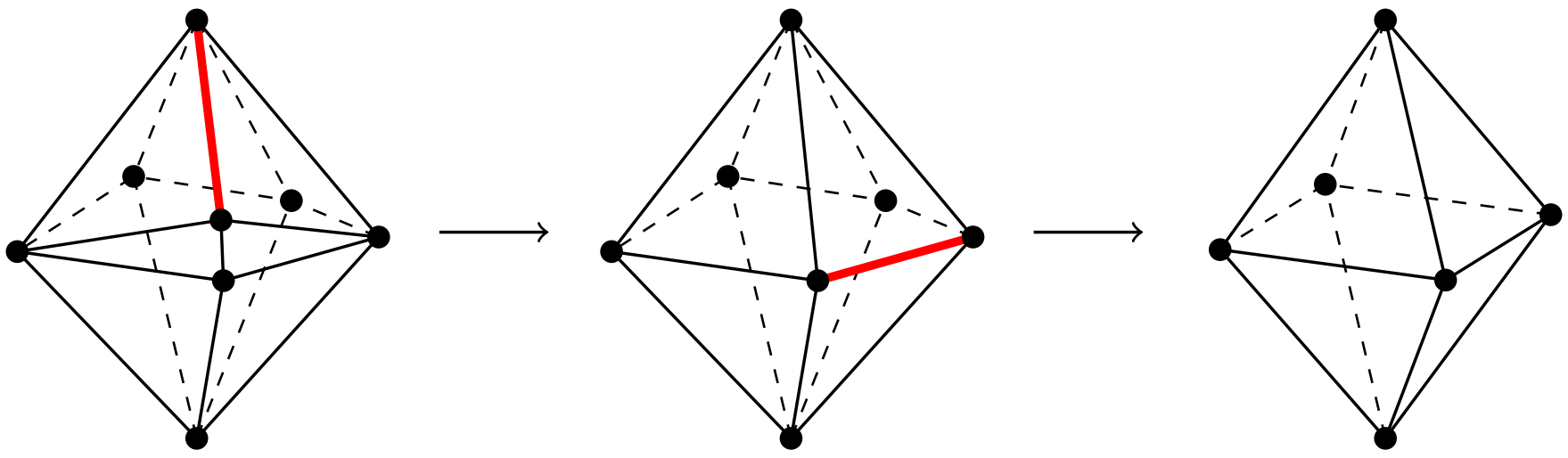
\begin{figure}[t] \centering
    \begin{tikzpicture}[scale=.9, edge/.style={line width=.65pt}, hidden/.style={line width=.5pt,dashed}, contracted/.style={line width=1.8pt,red}, point/.style={circle,fill=black,inner sep=1.7pt}]
        \begin{scope}[shift={(0,0)}]
            \coordinate (x) at (0,1.75); \coordinate (y) at (.2,.1); \coordinate (b) at (0,-1.7);
            \coordinate (p1) at (-1.48,-.16); \coordinate (p2) at (.22,-.40);
            \coordinate (p3) at (1.50,-.04); \coordinate (p4) at (.78,.26);
            \coordinate (p5) at (-.52,.46);
            \draw[hidden] (p3)--(p4)--(p5)--(p1);
            \draw[hidden] (x)--(p4) (x)--(p5) (b)--(p4) (b)--(p5);
            \draw[edge] (p1)--(p2)--(p3);
            \draw[edge] (x)--(p1) (x)--(p3) (y)--(p1) (y)--(p2) (y)--(p3);
            \foreach \v in {p1,p2,p3} \draw[edge] (b)--(\v);
            \draw[contracted] (x)--(y);
            \foreach \v in {x,y,b,p1,p2,p3,p4,p5} \node[point] at (\v) {};
        \end{scope}
        \draw[->,line width=.65pt] (2.0,0)--(2.9,0);
        \begin{scope}[shift={(4.9,0)}]
            \coordinate (t) at (0,1.75); \coordinate (b) at (0,-1.7);
            \coordinate (p1) at (-1.48,-.16); \coordinate (p2) at (.22,-.40);
            \coordinate (p3) at (1.50,-.04); \coordinate (p4) at (.78,.26);
            \coordinate (p5) at (-.52,.46);
            \draw[hidden] (p3)--(p4)--(p5)--(p1);
            \draw[hidden] (t)--(p4) (t)--(p5) (b)--(p4) (b)--(p5);
            \draw[edge] (p1)--(p2);
            \foreach \v in {p1,p2,p3} \draw[edge] (t)--(\v) (b)--(\v);
            \draw[contracted] (p2)--(p3);
            \foreach \v in {t,b,p1,p2,p3,p4,p5} \node[point] at (\v) {};
        \end{scope}
        \draw[->,line width=.65pt] (6.9,0)--(7.8,0);
        \begin{scope}[shift={(9.8,0)}]
            \coordinate (t) at (0,1.75); \coordinate (b) at (0,-1.7);
            \coordinate (q1) at (-1.363,-.144); \coordinate (q2) at (.496,-.395);
            \coordinate (q3) at (1.363,.144); \coordinate (q4) at (-.496,.395);
            \draw[hidden] (q3)--(q4)--(q1);
            \draw[hidden] (t)--(q4) (b)--(q4);
            \draw[edge] (q1)--(q2)--(q3);
            \foreach \v in {q1,q2,q3} \draw[edge] (t)--(\v) (b)--(\v);
            \foreach \v in {t,b,q1,q2,q3,q4} \node[point] at (\v) {};
        \end{scope}
    \end{tikzpicture}
    \caption{A flag $2$-sphere with eight vertices is reduced to the octahedral $2$-sphere by contracting the thick edges.}
    \label{fig:flag-stacked}
\end{figure}

The boundary of the $d$-dimensional cross-polytope is called the \emph{octahedral $(d-1)$-sphere}.
It has $\gamma_2=0$, and it takes the place of the simplex boundary for flag spheres.
We call a flag $(d-1)$-sphere \emph{flag-stacked} if it can be reduced to the octahedral $(d-1)$-sphere by edge contractions through flag spheres such that the link of each contracted edge is the octahedral $(d-3)$-sphere.
Figure~\ref{fig:flag-stacked} shows an example of such edge contractions with $d=3$.
In fact, every flag $2$-sphere is flag-stacked~\cite[Theorem~0.1]{Brinkmann-Larson-Souffriau-VanCleemput2015}, and our argument in Section~\ref{sec:main-proof} gives another proof.
The \emph{Lutz--Nevo conjecture} asserts that a flag simplicial $(d-1)$-sphere~$K$ with $d\ge4$ satisfies $\gamma_2(K)=0$ if and only if it is flag-stacked~\cite[Conjecture~6.1]{Lutz-Nevo2016}.
For duals of flag nestohedra, the conjecture was deduced in~\cite[Section~6]{Lutz-Nevo2016} from the edge subdivision construction of~\cite{Volodin2010} (see also~\cite[Theorem~8.7]{Buchstaber-Volodin2012}).
A related existence result for flag unimodular triangulations of boundaries of symmetric edge polytopes appears in~\cite[Theorem~4.4]{DAli-Juhnke-Kubitzke-Kohne-Venturello2023}.
We show that the characterization extends to flag $\F_2$-homology spheres.

\begin{theorem}[Lutz--Nevo conjecture]\label{thm:main}
    Let $K$ be a flag $\F_2$-homology $(d-1)$-sphere with $d\ge4$.
    Then $\gamma_2(K)=0$ if and only if $K$ is a flag-stacked sphere.
\end{theorem}

The Tor vanishing theorem of Section~\ref{sec:tor} and a diagonal argument in characteristic two yield Theorem~\ref{thm:singer} in Section~\ref{sec:singer}.
Corollary~\ref{cor:subcomplex} extends the vanishing conjectured in~\cite[Conjecture~0.5]{Davis-Okun2001} to flag subcomplexes of $\F_2$-homology spheres.
Section~\ref{sec:gamma} deduces Theorem~\ref{thm:gal} from Theorem~\ref{thm:singer}.
Sections~\ref{sec:common} and~\ref{sec:main-proof} use Corollaries~\ref{cor:rz} and~\ref{cor:subcomplex} together with the nonnegativity of $\gamma_2$ to prove Theorem~\ref{thm:main}.

\section{Preliminaries}\label{sec:prelim}

Unless otherwise specified, all simplicial complexes are finite.

We write $V(K)$ for the vertex set of a simplicial complex~$K$ and $K[U]$ for the \emph{full} (or \emph{induced}) subcomplex on $U\subseteq V(K)$.
The \emph{deletion} of a vertex $v$ is $K-v=K[V(K)\setminus\{v\}]$.
For a face $\sigma$ of $K$ we write $\lk_K(\sigma)$ for its link and $\st_K(\sigma)$ for its closed star.
A \emph{facet} is a maximal face.
The open and closed neighborhoods of a vertex $v$ in the graph of $K$ are denoted by~$N_K(v)$ and~$N_K[v]$, respectively.
We omit subscripts when the ambient complex is clear.
If $K$ is flag, then the link of every face is a full subcomplex of $K$.
In particular, $\lk_K(v)=K[N_K(v)]$.

We write $K\join L$ for the join of two simplicial complexes $K$ and $L$.
The octahedral $j$-sphere is the join $\cO_j=(S^0)^{\join(j+1)}$ of $j+1$ copies of the $0$-sphere~$S^0$.
Its nonadjacent vertex pairs are called \emph{opposite pairs}.
The join~$S^0\join K$ is called the \emph{suspension} of~$K$.
The join $v\join K$ with a single vertex $v$ is the \emph{cone} over $K$.
Write $S^0_{\{u,v\}}$ for the $0$-sphere on vertices $u$ and $v$.

\smallskip
\noindent\emph{Face numbers.}
For a simplicial complex $K$, let $f_i(K)$ denote the number of its $i$-dimensional faces, with $f_{-1}(K)=1$.
If $\dim K=d-1$, the \emph{$h$-polynomial} of $K$ is
$$
    h_K(t)=\sum_{i=0}^{d}f_{i-1}(K)t^i(1-t)^{d-i}.
$$
If $K$ is a homology sphere, its $\gamma$-numbers are defined by
$$
    h_K(t)=\sum_{j=0}^{\lfloor d/2\rfloor}\gamma_j(K)t^j(1+t)^{d-2j}.
$$
We set $\gamma_j(K)=0$ when $2j>d$.
We write $\gamma_K(t)=\sum_j\gamma_j(K)t^j$ for the \emph{$\gamma$-polynomial} of~$K$.
Comparing coefficients gives $\gamma_1(K)=f_0(K)-2d$ and
\begin{equation}\label{eq:gamma}
    \gamma_2(K)=f_1(K)-(2d-3)f_0(K)+2d(d-2).
\end{equation}
The suspension of $K$ has the same $\gamma$-polynomial as $K$.

\smallskip
\noindent\emph{Right-angled Artin groups.}
Let $\Gamma$ be a finite simplicial graph.
The \emph{right-angled Artin group}~$A_\Gamma$ has one generator for each vertex of~$\Gamma$, and two generators commute whenever their vertices span an edge.
There are no other relations.
For a vertex $x$ of $\Gamma$ we write $\Gamma-x$ for the full subgraph on the other vertices.
For any full subgraph $\Gamma'$ the inclusion induces an embedding $A_{\Gamma'}\to A_\Gamma$, since sending every generator outside $\Gamma'$ to $1$ defines a retraction.
By the defining relations, $A_\Gamma$ is obtained from $A_{\Gamma-x}$ by adjoining a generator~$x$ subject only to the relations $xh=hx$ for all $h\in A_{\Gamma[N_\Gamma(x)]}$.
This is an \emph{HNN extension} with stable letter $x$.

A group is \emph{residually torsion-free nilpotent} if every nontrivial element has nontrivial image in some torsion-free nilpotent quotient.
Right-angled Artin groups and their subgroups are residually torsion-free nilpotent~\cite{Duchamp-Krob1992}.
A group is \emph{locally indicable} if every nontrivial finitely generated subgroup admits a homomorphism onto $\Z$.
Every residually torsion-free nilpotent group is locally indicable.
Indeed, any nontrivial finitely generated subgroup maps onto a nontrivial finitely generated torsion-free nilpotent group~$N$.
Since a finitely generated nilpotent group with finite abelianization is finite, $N$ has infinite abelianization and hence maps onto~$\Z$.

\smallskip
\noindent\emph{Right-angled Coxeter groups.}
Let $K$ be a flag complex.
Its \emph{right-angled Coxeter group} $W_K$ has one generator $s_v$ for each vertex $v$ of $K$, with relations $s_v^2=1$ for all $v$ and $s_vs_w=s_ws_v$ for all edges $vw$.
Write $\Z_2$ for the cyclic group of order two.
For each face $\sigma$ of $K$, the generators $s_v$ with $v\in\sigma$ generate a subgroup $W_\sigma\cong\Z_2^{|\sigma|}$.
In particular, $W_\varnothing$ is trivial.

The \emph{Davis complex} $\Sigma_K$ is a contractible cube complex of dimension $\dim K+1$~\cite{Davis2008book}.
Its cubes correspond to the cosets $wW_\sigma$ with $w\in W_K$ and $\sigma\in K$, ordered by inclusion.
The cube corresponding to $wW_\sigma$ has dimension $|\sigma|$ and is said to have \emph{type} $\sigma$.
The action of $W_K$ by left multiplication is proper and cocompact, and the stabilizer of this cube is $wW_\sigma w^{-1}$.

\smallskip
\noindent\emph{Polyhedral products.}
Write $V=V(K)$.
For a pair $(X,A)$, the \emph{polyhedral product} over $K$ is
$$
    (X,A)^K=\bigcup_{\sigma\in K}X^\sigma\times A^{V\setminus\sigma}\subseteq X^V.
$$
The real Davis--Januszkiewicz space is $\RDJ_K=(\RP^\infty,\basepoint)^K$.
The inclusion of $\RDJ_K$ into the full product gives a homotopy fibration
$$
    \RZ_K=(D^1,S^0)^K\longrightarrow\RDJ_K\longrightarrow(\RP^\infty)^V,
$$
where $D^1=[-1,1]$ and $S^0=\{-1,1\}$~\cite[(2.9)]{Panov-Veryovkin2016}.
Since $K$ is flag, $\RDJ_K$ is a classifying space for $W_K$~\cite[Corollary~3.4]{Panov-Veryovkin2016}.
The inclusion induces the abelianization $W_K\to\Z_2^V$, sending $s_v$ to the standard basis vector indexed by~$v$.
Thus $\RZ_K$ is aspherical with fundamental group~$G_K=[W_K,W_K]$ of index $2^{f_0(K)}$ in $W_K$.

The group $G_K$ embeds in a right-angled Artin group~\cite[Proposition~5(2)]{Linnell-Okun-Schick2012}.
Hence $G_K$ and all its subgroups are residually torsion-free nilpotent and locally indicable.

The universal covering $\Sigma_K\to\RZ_K$ identifies $\RZ_K$ with the cubical quotient $\Sigma_K/G_K$~\cite[Section~6.4.3]{Davis-Okun2001}.
The cubes of type~$\sigma$ in~$\RZ_K$ are the products $[-1,1]^\sigma\times\{\varepsilon\}$ with $\varepsilon\in\{-1,1\}^{V\setminus\sigma}$.
A cube $c$ of type~$\sigma$ lies in exactly one cube of type~$\tau$ for each face~$\tau$ containing~$\sigma$.
Hence the link of $c$ is $\lk_K(\sigma)$.
In particular, if $K$ is an $\F_2$-homology $(d-1)$-sphere, then the link of each cube of type~$\sigma$ is an $\F_2$-homology $(d-1-|\sigma|)$-sphere.
If $K$ is a PL~sphere, then $\RZ_K$ is a closed PL~manifold~\cite[Theorem~2.3]{Cai2017}.
Moreover, whenever $\RZ_K$ is a topological manifold, it admits a stably parallelizable smooth structure~\cite[Theorem~A]{Choi-Jang2026smooth}.

\smallskip
\noindent\emph{Local coefficients.}
Let $k$ be a field and let $G$ be a group.
We write $kG$ for the group algebra of $G$ over $k$.
Modules are left modules unless stated otherwise.

Let $X$ be a connected simplicial complex with fundamental group $G$ and universal cover~$\tilde X$.
The group $G$ acts on $\tilde X$ by deck transformations.
The simplicial chain complex~$C_\bullet(\tilde X)$ with coefficients in $k$ is a complex of free $kG$-modules.
A basis in each degree is given by one lift of each simplex of $X$.
For a $kG$-module $M$, the \emph{cochains} and the \emph{chains} of $X$ with coefficients in $M$ are
$$
    C^j(X;M)=\Hom_{kG}(C_j(\tilde X),M) \wideand C_j(X;M)=M\otimes_{kG}C_j(\tilde X),
$$
where in the second formula we give $M$ the right action $m\cdot g=g^{-1}m$ for $g\in G$.
The coboundary is given by $\delta f=f\circ\partial$, where $\partial$ is the boundary map.
We write $H^j(X;M)$ and $H_j(X;M)$ for the cohomology and the homology of these complexes.
For the trivial module $M=k$ we get the usual groups with coefficients in $k$.
The same conventions apply to cube complexes, using the cellular chains of their universal covers.

For a right $kG$-module $N$, the group homology $H_j(G;N)=\Tor^{kG}_j(N,k)$ is the homology of $N\otimes_{kG}P_\bullet$ for any free resolution $P_\bullet$ of the trivial left $kG$-module~$k$.
If $X$ is aspherical, then $C_\bullet(\tilde X)$ is such a resolution, so $H_j(X;M)\cong H_j(G;M)$ with the right action on $M$ defined above.

\section{Tor vanishing}\label{sec:tor}

A \emph{division ring} is a nonzero ring in which every nonzero element has an inverse.
The rank $\rk_\cE A$ of a matrix over a division ring $\cE$ is its right column rank, equivalently its left row rank.
It is unchanged by extension of division rings, as is seen by row reduction.
For a subring $R$ of a division ring $\cE$, the \emph{division closure} of $R$ in $\cE$ is the smallest division subring of $\cE$ containing $R$.

Let $G$ be a locally indicable group and $k$ a field.
A \emph{Hughes-free division ring} for $kG$ is a division ring $\cD$ that contains $kG$ as a subring and has the following two properties.
First, $\cD$ is the division closure of $kG$.
Second, let $H$ be a nontrivial finitely generated subgroup of $G$, let $N$ be a normal subgroup of $H$ with $H/N\cong\Z$, and let $t\in H$ be an element whose image generates $H/N$.
Then the powers $t^i$ with $i\in\Z$ are linearly independent over the division closure of $kN$ in $\cD$.
This means that if $\sum_ix_it^i=0$ for elements $x_i$ of this division closure, only finitely many of them nonzero, then all $x_i$ are zero.
Hughes proved that a Hughes-free division ring for $kG$ is unique up to an isomorphism that is the identity on~$kG$~\cite{Hughes1970} (see also~\cite[Theorem~7.1]{Dicks-Herbera-Sanchez2004}).
When it exists, we denote this division ring by $\cD_G$, suppressing $k$ from the notation.
The field $k$ is central in $\cD_G$ since it is central in $kG$ and $kG$ generates $\cD_G$ as a division ring.
If $G$ is residually torsion-free nilpotent, then $\cD_G$ exists and is \emph{universal}~\cite[Theorem~1.1]{Jaikin-Zapirain2021}.
Universality means that for every ring homomorphism $\psi$ from $kG$ to a division ring $\cE$ and every matrix $A$ over $kG$ we have
$$
    \rk_\cE\psi(A)\le\rk_{\cD_G}A,
$$
where $\psi(A)$ is obtained by applying $\psi$ to the entries of $A$.

Suppose that $\cD_G$ exists and let $H$ be a subgroup of $G$.
The division closure of $kH$ in~$\cD_G$ is a Hughes-free division ring for $kH$.
Indeed, the finitely generated subgroups of~$H$ are finitely generated subgroups of $G$, and for every subgroup $N$ of $H$ the division closure of~$kN$ is the same in both division rings.
We identify this division closure with $\cD_H$.

We first express the Tor groups in terms of group homology.
Let $k$ be a field, let $G$ be a residually torsion-free nilpotent group, and put $\cD=\cD_G$.
In $\Tor^{kG}_j(\cD,\cD)$, $kG$ acts by right multiplication on the first copy of $\cD$ and by left multiplication on the second.
Give $T_G=\cD\otimes_k\cD$ the right $G$-action
$$
    (a\otimes b)\cdot g=ag\otimes g^{-1}b.
$$
Left multiplication on the first factor and right multiplication on the second commute with this action.
We call them the \emph{outer actions} on $T_G$.

\begin{lemma}\label{lem:tor-homology}
    For every $j$ we have $\Tor^{kG}_j(\cD,\cD)\cong H_j(G;T_G)$.
    In degree zero multiplication identifies both sides with $\cD$.
\end{lemma}
\begin{proof}
    Take a free $kG$-resolution $P_\bullet$ of $k$.
    Then $P_\bullet\otimes_k\cD$ with diagonal action resolves $\cD$ by free left $kG$-modules.
    Indeed, on each free summand the map $g\otimes b\mapsto g\otimes g^{-1}b$ changes the diagonal action to the action on the first factor alone.
    Now the map
    $$
        \cD\otimes_{kG}(P_\bullet\otimes_k\cD)\longrightarrow T_G\otimes_{kG}P_\bullet
    $$
    sending $a\otimes(p\otimes b)$ to $(a\otimes b)\otimes p$ is a chain isomorphism.
    The action defining $T_G$ makes both the map and its inverse balanced.
    
    In $\cD\otimes_{kG}\cD$ we have $ax\otimes b=a\otimes xb$ for $x\in kG$.
    The set of $x$ for which this holds for all $a,b$ is a division subring.
    For inverses, apply the identity to $ax^{-1}$ and $x^{-1}b$.
    Thus it holds for every $x\in\cD$, and multiplication has inverse $b\mapsto1\otimes b$.
\end{proof}

When $G$ is a subgroup of a right-angled Artin group, we compute $H_j(G;T_G)$ using the action on a tree arising from the HNN extension in Section~\ref{sec:prelim}.
The main step is to show that the boundary map of the tree remains injective after tensoring with $T_G$ (Lemma~\ref{lem:edge}).
For this we first show that certain homomorphisms defined on $kG$ extend to $\cD$.

For a division ring $\cE$ we use a central variable $u$ and write $\cE[[u]]$ and $\cE((u))$ for the power series ring and the Laurent series division ring.
We write $f(0)$ for the constant term of $f\in\cE[[u]]$.
A square matrix over $\cE[[u]]$ is invertible if its constant term is invertible, by the geometric series.

\begin{lemma}\label{lem:extension}
    Let $\cE$ be a division ring containing $\cD$, and let $\rho:kG\to\cE[[u]]$ be a ring homomorphism with $\rho(x)(0)=x$ for $x\in kG$.
    Then $\rho$ extends to a homomorphism $\cD\to\cE[[u]]$ with the same property.
\end{lemma}
\begin{proof}
    Let $\cD'$ be the division closure of $\rho(kG)$ in $\cE((u))$.
    A square matrix over $kG$ invertible over $\cD$ becomes invertible over $\cE[[u]]$ under $\rho$, hence over $\cD'$ since rank is unchanged by an extension of division rings.
    The converse follows from the universality of $\cD$.
    Thus $\cD$ and $\cD'$ invert the same matrices over $kG$.
    Since each is generated as a division ring by the image of $kG$, Cohn's criterion~\cite[Theorem~7.2.7]{Cohn2006book} gives an isomorphism $\alpha:\cD\to\cD'$ extending $\rho$.
    The elements $x$ for which $\alpha(x)\in\cE[[u]]$ and $\alpha(x)(0)=x$ form a division subring containing $kG$.
    This subring is all of $\cD$.
\end{proof}

For a left $G$-set $S$, write $k[S]$ for the permutation module with basis $S$ and left $kG$-action induced by the action of $G$ on $S$.

\begin{lemma}\label{lem:edge}
    Let $G$ be a residually torsion-free nilpotent group acting on a tree $\mathcal T$ without inversions.
    Choose a $G$-invariant orientation of the edges, and let $E$ and $V$ be the sets of oriented edges and vertices.
    The boundary map
    $$
        \partial:M=T_G\otimes_{kG} k[E]\longrightarrow T_G\otimes_{kG} k[V]
    $$
    is injective.
\end{lemma}
\begin{proof}
    We assign a weight to each edge and multiply the weights along paths from a fixed root.
    We recover the generator of $M$ corresponding to each edge from the linear term of the difference between the products at its endpoints.
    
    The outer actions on $T_G$ make $M$ a $\cD$-bimodule.
    For $e\in E$ put $z_e=(1\otimes1)\otimes e$.
    The balancing relation gives
    $$
        z_{ge}=(g\otimes g^{-1})\otimes e=gz_eg^{-1}.
    $$
    To multiply these elements, take the tensor ring
    $$
        \cD\oplus M\oplus(M\otimes_{\cD}M)\oplus\cdots .
    $$
    By~\cite[Corollaries~2.5.2 and~7.5.14]{Cohn2006book} this ring is a free ideal ring and embeds in a division ring.
    Let $\cE$ be the division closure of its image.
    Then $\cD\subseteq\cE$, and $M$ embeds in $\cE$ as a $\cD$-bimodule.
    The field $k$ is central in $\cE$, since it is central in $\cD$ and its two actions on $M$ agree.
    
    Give $e$ the weight $1+uz_e$ and give the reverse traversal the inverse weight.
    Fix a vertex~$o$ and let $U_x$ be the product of the weights along the path from $o$ to $x$, in traversal order.
    Backtracking cancels, and translation by $g$ conjugates each weight by $g$.
    Following the path from $o$ to $go$ and then the translate of the path from $o$ to $x$ therefore gives
    $$
        U_{gx}=U_{go} gU_xg^{-1}.
    $$
    It follows that $\rho(g)=U_{go}g$ defines a group homomorphism into the units of $\cE[[u]]$.
Since $k$ is central in $\cE$, the $k$-linear extension of $\rho$ is a ring homomorphism whose constant term is the inclusion of $kG$.
Lemma~\ref{lem:extension} therefore extends $\rho$ to $\cD$.
    
    Define a $k$-linear map on the target of $\partial$ by
    $$
        F\bigl((a\otimes b)\otimes x\bigr)=\rho(a)U_xb\in\cE[[u]].
    $$
    It is well defined because $\rho(ag)U_xg^{-1}b=\rho(a)U_{gx}b$.
    For $e:x\to y$ we have $U_y=U_x(1+uz_e)$, even if the path to $x$ passes through $y$.
    Hence
    $$
        F\partial\bigl((a\otimes b)\otimes e\bigr) =\rho(a)(U_y-U_x)b=u\rho(a)U_x z_e b.
    $$
    The coefficient of $u$ is $az_eb=(a\otimes b)\otimes e$.
    Thus taking this coefficient in $F\partial$ gives the embedding $M\hookrightarrow\cE$, proving injectivity.
\end{proof}

\begin{lemma}[Shapiro's lemma, cf.~{\cite[Proposition~III.6.2 and (VII.7.6)]{Brown1982book}}]\label{lem:shapiro}
    Let $G$ be a group, $k$ a field, $N$ a right $kG$-module, and $S$ a left $G$-set.
    Choose a set $R$ of representatives for the $G$-orbits in $S$.
    For every $j\ge0$ we have
    $$
        \Tor^{kG}_j(N,k[S])\cong\bigoplus_{s\in R} H_j(G_s;N),
    $$
    where $G_s$ is the stabilizer of $s$ and $N$ is viewed as a right $kG_s$-module by restriction.
\end{lemma}

\begin{theorem}\label{thm:tor}
    Let $G$ be a subgroup of a right-angled Artin group, let $k$ be a field, and let $\cD$ be the Hughes-free division ring of $kG$.
    Then $\cD\otimes_{kG}\cD\cong\cD$ and $\Tor^{kG}_j(\cD,\cD)=0$ for all $j>0$.
\end{theorem}
\begin{proof}
    By Lemma~\ref{lem:tor-homology} it remains to show that $H_j(G;T_G)=0$ for $j>0$.
    Let $G\le A_\Gamma$ and induct on the number of vertices of $\Gamma$.
    The empty graph gives the trivial group.
    Otherwise choose a vertex $x$ of $\Gamma$ and put $B=A_{\Gamma-x}$ and $C=A_{\Gamma[N_\Gamma(x)]}$.
    Consider the graph with vertex set $V=A_\Gamma/B$ and oriented edge set $E=A_\Gamma/C$.
    For $g\in A_\Gamma$, the edge $gC$ runs from $gB$ to $gxB$.
    The endpoints are well defined since $C\le B$ and $x$ commutes with every element of $C$.
    By~\cite[Section~I.5.3, Theorem~12]{Serre1980book}, this graph is a tree, called the \emph{Bass--Serre tree} of the HNN extension in Section~\ref{sec:prelim}.

    The action of $G$ by left multiplication preserves the orientation and hence has no inversions.
    The stabilizers in $G$ of $gB$ and $gC$ are $G\cap gBg^{-1}$ and $G\cap gCg^{-1}$, respectively.
    Thus each stabilizer $H$ embeds in a right-angled Artin group on fewer vertices.
    By induction and Lemma~\ref{lem:tor-homology}, $H_j(H;T_H)=0$ for $j>0$.
    Choosing a right $\cD_H$-basis of the first copy of~$\cD_G$ and a left $\cD_H$-basis of the second expresses $T_G$ as a direct sum of copies of $T_H$ over~$kH$.
    Hence $H_j(H;T_G)=0$ for $j>0$.
    
    Since the tree is contractible, its augmented cellular chain complex gives an exact sequence of left $kG$-modules
    $$
        0\longrightarrow k[E]\longrightarrow k[V]\longrightarrow k\longrightarrow0.
    $$
    Applying Lemma~\ref{lem:shapiro} to $E$ and $V$ with $N=T_G$ gives $\Tor^{kG}_j(T_G,k[E])=\Tor^{kG}_j(T_G,k[V])=0$ for $j>0$.
    The long exact sequence in $\Tor$ now gives $H_j(G;T_G)=0$ for $j\ge2$ and identifies $H_1(G;T_G)$ with the kernel of the boundary map in Lemma~\ref{lem:edge}.
    This map is injective, so $H_1(G;T_G)=0$.
\end{proof}

\section{Singer vanishing}\label{sec:singer}

To prove Theorem~\ref{thm:singer}, we first relate cohomology with division ring coefficients to the two kinds of $\ell^2$-Betti numbers.
A diagonal argument over $\F_2$ then allows us to deduce vanishing below the middle degree from the Tor vanishing theorem of Section~\ref{sec:tor}.

Let $X$ be a finite connected simplicial complex with fundamental group $G$.
For our purposes, we say that $X$ satisfies \emph{Poincar\'e duality of dimension $n$ over $\F_2$ with all local coefficients}, or briefly Poincar\'e duality of dimension $n$ over $\F_2$, if
$$
    H^j(X;M)\cong H_{n-j}(X;M)
$$
for every $\F_2G$-module $M$ and every $j$.
Every finite simplicial complex homotopy equivalent to a closed $n$-manifold satisfies this condition by Poincar\'e duality with local coefficients, since the orientation character plays no role over $\F_2$~\cite{Wall1967}.
If $X$ satisfies this condition, then so does every connected finite cover~$X'$ of~$X$.
Indeed, the fundamental group $G'$ of~$X'$ is a subgroup of finite index in~$G$, and $\tilde X$ is also the universal cover of~$X'$.
For an $\F_2G'$-module~$M'$, adjunction gives
$$
    H^j(X';M')\cong H^j\bigl(X;\Hom_{\F_2G'}(\F_2G,M')\bigr)
    \wideand
    H_j(X';M')\cong H_j(X;\F_2G\otimes_{\F_2G'}M'),
$$
and the two coefficient modules are isomorphic since $G'$ has finite index in $G$~\cite[Proposition~III.5.9]{Brown1982book}.

\begin{lemma}\label{lem:involution}
Let $k$ be a field and let $G$ be a locally indicable group for which the Hughes-free division ring $\cD_G$ of $kG$ exists.
The map $g\mapsto g^{-1}$ extends uniquely to a $k$-linear anti-involution $x\mapsto x^*$ of $\cD_G$.
It preserves $\cD_H$ for every subgroup $H$ of $G$.
\end{lemma}

\begin{proof}
Embed $kG$ in the opposite ring $\cD_G^{\mathrm{op}}$ by extending $g\mapsto g^{-1}$ linearly.
Taking the opposite ring leaves all division closures unchanged as sets.
For $H,N,t$ as in the definition of Hughes-freeness in Section~\ref{sec:tor}, a relation among the powers of $t$ in this embedding reads $\sum_i t^{-i}x_i=0$ in $\cD_G$, with $x_i\in\cD_N$.
Since $t$ normalizes $N$, we have $t^{-i}x_it^i\in\cD_N$.
Moving the coefficients to the left therefore shows that all $x_i$ vanish.
Hughes' uniqueness theorem now gives the desired isomorphism $\cD_G\to\cD_G^{\mathrm{op}}$.
It preserves each $\cD_H$ since it preserves $kH$.
As $\cD_G$ is generated by $kG$ as a division ring, the extension is unique and its square is the identity.
\end{proof}

Let $X$ be a finite connected simplicial complex whose fundamental group $G$ is residually torsion-free nilpotent.
The Linnell skew field of~\cite[Section~2.1]{Avramidi-Okun-Schreve2026} is $\cD_G$ by Hughes' theorem.
Indeed, the Linnell condition gives linear independence of coset representatives over the division closure of a subgroup algebra, in particular of the powers of $t$ in the definition of Hughes-freeness.
Left multiplication gives the $kG$-action on $\cD_G$, so $H^j(X;\cD_G)$ and $H_j(X;\cD_G)$ are finite-dimensional right $\cD_G$-spaces.
For $k=\F_2$ we call the number
$$
    b^{(2)}_j(X;\F_2)=\dim_{\cD_G}H_j(X;\cD_G)
$$
the $j$th \emph{mod-two $\ell^2$-Betti number} of $X$.
It is the $\F_2$-$L^2$-Betti number of~\cite[Section~2]{Avramidi-Okun-Schreve2026}.
For $k=\Q$ the number $\dim_{\cD_G}H_j(X;\cD_G)$ is the $j$th $\ell^2$-Betti number $b^{(2)}_j(X)$ of the universal cover of $X$ with respect to $G$~\cite[Section~2.1]{Avramidi-Okun-Schreve2026}.
In~\cite{Avramidi-Okun-Schreve2026} the right $kG$-action on $\cD_G$ is given by right multiplication.
For $x,y\in\cD_G$ and $g\in G$, the anti-involution of Lemma~\ref{lem:involution} satisfies
$$
    (yxg)^*=g^{-1}x^*y^*.
$$
Thus $x\mapsto x^*$ identifies this right action with our action $x\cdot g=g^{-1}x$.
It exchanges left and right scalar multiplication, so the two conventions give the same dimensions.

\begin{lemma}\label{lem:rank}
For $X$ and $G$ as above, and any field $k$, we have
$$
    \dim_{\cD_G} H^j(X;\cD_G)=\dim_{\cD_G} H_j(X;\cD_G).
$$
\end{lemma}
\begin{proof}
Write $\cD=\cD_G$ and form $P_\bullet=\cD\otimes_{kG}C_\bullet(\tilde X)$ using ordinary right multiplication on~$\cD$.
By adjunction $C^\bullet(X;\cD)=\Hom_{\cD}(P_\bullet,\cD)$, the dual of a complex of finite-dimensional left $\cD$-spaces.
Duality is exact, so the claim follows from the change of convention above.
\end{proof}

For $k=\Q$ and $k=\F_2$ we have
$$
    \dim_{\cD_G}H_j(X;\cD_G)=\inf_H\frac{\dim_kH_j(\tilde X/H;k)}{[G:H]},
$$
where $H$ runs over the subgroups of finite index in $G$~\cite[Theorem~2.5]{Avramidi-Okun-Schreve2026}.
For every finite complex $Y$ the universal coefficient theorem gives $\dim_{\Q}H_j(Y;\Q)\le\dim_{\F_2}H_j(Y;\F_2)$.
Hence $b^{(2)}_j(X)\le b^{(2)}_j(X;\F_2)$.

More generally, let $X$ be a finite connected simplicial complex such that a subgroup $G'$ of finite index in $\pi_1(X)$ is residually torsion-free nilpotent, and let $X'$ be the corresponding covering of $X$.
We put $b^{(2)}_j(X;\F_2)=b^{(2)}_j(X';\F_2)/[\pi_1(X):G']$, which does not depend on the choice of $G'$~\cite[Section~2.1]{Avramidi-Okun-Schreve2026}.
The ordinary $\ell^2$-Betti numbers satisfy $b^{(2)}_j(X)=b^{(2)}_j(X')/[\pi_1(X):G']$~\cite[Theorem~1.35(9)]{Luck2002book}.

Let $k=\F_2$, let $X$ be a connected simplicial complex with fundamental group $G$, and let $M$ be any $kG$-module.
Give $M\otimes M=M\otimes_kM$ the diagonal action.
The interchange~$\tau$ of the two factors commutes with this action.
Put $S=\ker(1+\tau)$ and $I=\operatorname{im}(1+\tau)$.
Since $(1+\tau)^2=0$, we have $I\subseteq S$.

\begin{lemma}\label{lem:frobenius}
The map $m\mapsto m\otimes m$ induces an isomorphism of $kG$-modules $M\to S/I$.
\end{lemma}
\begin{proof}
The cross terms in $(m+m')\otimes(m+m')$ sum to $(1+\tau)(m\otimes m')$, so the induced map is additive, hence $k$-linear.
It is $G$-equivariant.
For a basis $(e_\alpha)$ of $M$ over $k$, the tensors $e_\alpha\otimes e_\alpha$ together with the sums $e_\alpha\otimes e_\beta+e_\beta\otimes e_\alpha$ for unordered pairs of distinct indices form a basis of $S$.
The sums alone form a basis of $I$.
\end{proof}

\begin{proposition}\label{prop:diagonal}
Let $X$ and $M$ be as above, and let $n\ge0$ be an integer.
If $H^j(X;M\otimes_k M)=0$ for all $j<n$, then $H^j(X;M)=0$ for all $j$ with $2j<n$.
\end{proposition}
\begin{proof}
Write $H^j(-)=H^j(X;-)$.
Suppose otherwise and let $p$ be the least integer with $H^p(M)\ne0$.
Then $2p<n$.
Lemma~\ref{lem:frobenius} gives two short exact sequences
$$
    0\longrightarrow S\longrightarrow M\otimes M\xrightarrow{1+\tau} I\longrightarrow0
    \wideand
    0\longrightarrow I\longrightarrow S\xrightarrow{\varphi} M\longrightarrow0,
$$
where $\varphi(m\otimes m)=m$.
We first show that $H^p(S)=0$.
Indeed $H^0(S)=0$ by the first sequence, and for $0\le q<p$ we have
$$
    H^q(S)=0\quad\Longrightarrow\quad H^q(I)=0
    \quad\Longrightarrow\quad H^{q+1}(S)=0 .
$$
The first implication uses the second sequence and $H^{q-1}(M)=0$.
The second uses the first sequence and $H^{q+1}(M\otimes M)=0$.

We now lift a cocycle $a$ representing a nonzero class in $H^p(M)$ to an $S$-valued cocycle.
Order the vertices of $X$ and lift the order on each simplex to $\tilde X$.
For Steenrod's cup-$i$ diagonals~\cite{Steenrod1947}, we use the formulas in~\cite[Definition~7]{Medina-Mardones2023}.
These are natural maps $\Delta_i\colon C_\bullet(\tilde X)\to C_\bullet(\tilde X)\otimes_k C_\bullet(\tilde X)$ of degree $i$, with $\Delta_{-1}=0$.
They satisfy
$$
    \partial\Delta_i+\Delta_i\partial=(1+\tau)\Delta_{i-1}
    \wideand
    \Delta_p(s)=s\otimes s
$$
for every $i\ge0$ and every simplex $s$ of dimension $p$~\cite[(5), Example~9 and Theorem~10]{Medina-Mardones2023}.
Here $\tau$ also denotes interchange on chains.
The maps are $G$-equivariant since deck transformations preserve the simplex orders.

Put $c_{-1}=0$ and $c_i=(a\otimes a)\Delta_i\in C^{2p-i}(X;M\otimes M)$ for $0\le i\le p$, extending $a$ by zero in other degrees.
Since $a$ is a cocycle, the identities above give
$$
    \delta c_i=(1+\tau)c_{i-1}
    \wideand
    c_p(s)=a(s)\otimes a(s).
$$
Thus $c_p$ takes values in $S$ and $\varphi c_p=a$.
We correct $c_p$ by an $I$-valued cochain to make it a cocycle.

Start with the cocycle $b_0=c_0$.
For $0\le i<p$, given a cocycle $b_i$ with $b_i-c_i$ taking values in $I$, choose $w_i\in C^{2p-i-1}(X;M\otimes M)$ with $\delta w_i=b_i$.
Such a cochain exists since $2p-i<n$ and hence $H^{2p-i}(M\otimes M)=0$.
Put $b_{i+1}=c_{i+1}+(1+\tau)w_i$.
Then $b_{i+1}-c_{i+1}$ takes values in $I$ and
$$
    \delta b_{i+1}=(1+\tau)c_i+(1+\tau)\delta w_i=(1+\tau)(c_i+b_i)=0,
$$
since $I\subseteq\ker(1+\tau)$ and $k=\F_2$.
Thus $b_p$ is a cocycle and $b_p-c_p$ takes values in $I$.
Since $c_p$ takes values in $S$ and $I=\ker\varphi$, we have $b_p\in C^p(X;S)$ and $\varphi b_p=a$.
This contradicts $H^p(S)=0$ since $a$ represents a nonzero class.
\end{proof}

Keep $k=\F_2$.
We first treat the case where the fundamental group itself embeds in a right-angled Artin group.

\begin{proposition}\label{prop:dvanish}
Let $X$ be a finite connected aspherical simplicial complex that satisfies Poincar\'e duality of dimension $n$ over $\F_2$.
If its fundamental group $G$ embeds in a right-angled Artin group, then
$$
    H^j(X;\cD_G)=0\wideand H_j(X;\cD_G)=0
$$
for all $j$ with $2j\ne n$.
\end{proposition}

\begin{proof}
Write $\cD=\cD_G$ and give $\cD\otimes_k\cD$ the diagonal $G$-action.
As a right module it has the action $(a\otimes b)\cdot g=g^{-1}a\otimes g^{-1}b$.
The map $a\otimes b\mapsto a^*\otimes b$ is an isomorphism from this right module onto $T_G$, since $(g^{-1}a)^*=a^*g$ by Lemma~\ref{lem:involution}.
For $j<n$, Poincar\'e duality and asphericity give
$$
    H^j(X;\cD\otimes_k\cD)
    \cong H_{n-j}(X;\cD\otimes_k\cD)
    \cong H_{n-j}(G;T_G)=0,
$$
where the last equality follows from Lemma~\ref{lem:tor-homology} and Theorem~\ref{thm:tor}.
Proposition~\ref{prop:diagonal} now gives $H^j(X;\cD)=0$ for $2j<n$.
By Poincar\'e duality, $H_j(X;\cD)=0$ for $2j>n$.
The remaining assertions follow from Lemma~\ref{lem:rank}.
\end{proof}

\begin{proof}[Proof of Theorem~\ref{thm:singer}]
Let $G'$ be a subgroup of finite index in $\pi_1(X)$ that embeds in a right-angled Artin group, and let $X'$ be the corresponding covering of $X$.
The finite cover~$X'$ is connected and aspherical, and it inherits Poincar\'e duality of dimension $n$ over~$\F_2$ as shown above.
The group $G'$ is residually torsion-free nilpotent by Section~\ref{sec:prelim}.
For $2j\ne n$, Proposition~\ref{prop:dvanish} and the comparison above give
$$
    0\le b^{(2)}_j(X')\le b^{(2)}_j(X';\F_2)=0 .
$$
Dividing by $[\pi_1(X):G']$ gives both assertions.
\end{proof}

For a flag complex $T$, the square-summable cellular chains of $\Sigma_T$ form a chain complex of Hilbert spaces.
Its \emph{reduced $\ell^2$-homology} is the space of cycles modulo the closure of the space of boundaries.
We write $\beta_j(T)$ for the von Neumann dimension of this homology in degree $j$ with respect to $W_T$.
Since $\Sigma_T$ is the universal cover of $\RZ_T$ and $[W_T:G_T]=2^{f_0(T)}$, we have $\beta_j(T)=2^{-f_0(T)}b^{(2)}_j(\RZ_T)$ by~\cite[Section~3.3.3]{Davis-Okun2001}.
With the same normalization, we set $\beta_j(T;\F_2)=2^{-f_0(T)}b^{(2)}_j(\RZ_T;\F_2)$.

To verify Poincar\'e duality for $\RZ_K$, we use the cubical analogue of the dual-block construction in~\cite[Section~64]{Munkres1984book}.

\begin{lemma}\label{lem:rz-duality}
Let $K$ be a flag $\F_2$-homology $(d-1)$-sphere.
Then
$$
    H^j(\RZ_K;M)\cong H_{d-j}(\RZ_K;M)
$$
for every $\F_2G_K$-module $M$ and every $j$.
In particular $\RZ_K$ satisfies Poincar\'e duality of dimension $d$ over $\F_2$.
\end{lemma}

\begin{proof}
In the barycentric subdivision of $\RZ_K$, let $B(c)$ consist of the chains of cubes whose least cube contains $c$.
This is the cone on the subcomplex $\partial B(c)$ of chains whose least cube strictly contains $c$.
If $c$ has type $\sigma$, its cofaces correspond to the faces of $K$ containing~$\sigma$.
Thus $\partial B(c)$ is the barycentric subdivision of $\lk_K(\sigma)$, and $B(c)$ has relative homology modulo $\partial B(c)$ equal to $\F_2$ in degree $d-\dim c$ and zero elsewhere.
For a top-dimensional cube the block is a point with empty boundary.

Filter the subdivision by the unions $Z_q$ of the blocks with $\dim c\ge d-q$, starting with $Z_{-1}=\varnothing$.
For $\dim c=d-q$ we have $B(c)\cap Z_{q-1}=\partial B(c)$, and distinct new blocks meet only in $Z_{q-1}$.
Each block is contractible, so the coefficient system on $B(c)$ is constant with fiber $M_c$ at the barycenter of $c$.
By excision the spectral sequence of this filtration has
$$
    E^1_{q,t}=H_{q+t}(Z_q,Z_{q-1};M)
    \cong
    \begin{cases}
        \displaystyle\bigoplus_{\dim c=d-q} M_c & \text{if }t=0,\\
        0 & \text{otherwise}.
    \end{cases}
$$
Hence the single row $E^1_{*,0}$, with the connecting maps of successive triples, computes $H_*(\RZ_K;M)$.

The generator of $H_q(B(c),\partial B(c);\F_2)$ is represented by the sum of all complete flags $c=c_0\subsetneq\cdots\subsetneq c_q$ ending in a $d$-cube.
To represent $m\in M_c$, give each flag the coefficient $m$ at its first vertex.
Suppose $q>0$.
In the boundary, each term obtained by deleting an intermediate cube occurs twice, since there are two ways to fill the gap.
Deleting the last cube also gives pairs, since each $(d-1)$-cube has two cofaces of dimension $d$.
These terms cancel over $\F_2$.
Deleting $c_0$ transports $m$ to the barycenter of $c_1$.
Grouping the remaining flags by $c_1$ therefore gives exactly the cubical coboundary of $\RZ_K$.
\end{proof}

\begin{corollary}\label{cor:rz}
Let $K$ be a flag $\F_2$-homology $(d-1)$-sphere.
Then $H^j(\RZ_K;\cD_{G_K})=0$ and $H_j(\RZ_K;\cD_{G_K})=0$ for all $j$ with $2j\ne d$.
Moreover $\beta_j(K)=\beta_j(K;\F_2)=0$ for all $j$ with $2j\ne d$.
\end{corollary}

\begin{proof}
By Section~\ref{sec:prelim}, the barycentric subdivision of $\RZ_K$ is a finite connected aspherical simplicial complex whose fundamental group $G_K$ embeds in a right-angled Artin group.
By Lemma~\ref{lem:rz-duality} it satisfies Poincar\'e duality of dimension $d$ over $\F_2$.
Hence Proposition~\ref{prop:dvanish} and Theorem~\ref{thm:singer} apply to it.
\end{proof}

The next corollary extends the vanishing conjectured in~\cite[Conjecture~0.5]{Davis-Okun2001} to flag subcomplexes of $\F_2$-homology spheres and establishes its mod-two analogue.

\begin{corollary}\label{cor:subcomplex}
Let $Q$ be a flag complex that is a subcomplex of an $\F_2$-homology $(n-1)$-sphere.
Then $\beta_j(Q)=\beta_j(Q;\F_2)=0$ for all $j$ with $2j>n$.
\end{corollary}

\begin{proof}
We argue by induction on $n$, the case $n=0$ being immediate.
Let $K$ be the ambient $\F_2$-homology sphere and let $L=b(K,Q)$ be the barycentric subdivision of $K$ relative to~$Q$~\cite[Section~4.2]{Avramidi-Okun-Schreve2026}.
Since $Q$ is flag, $L$ is a flag $\F_2$-homology $(n-1)$-sphere in which $Q$ is full.

Fix $j$ with $2j>n$.
By Corollary~\ref{cor:rz}, $\beta_j(L;\F_2)=0$.
Delete the vertices of $L$ outside~$Q$ one at a time.
When we delete $v$ from the current full subcomplex $T$ of $L$, its link~$\lk_T(v)$ is full in the $\F_2$-homology $(n-2)$-sphere $\lk_L(v)$.
Since $2j>n-1$, induction gives $\beta_j(\lk_T(v);\F_2)=0$.
Hence, by~\cite[Lemma~3.2]{Avramidi-Okun-Schreve2026},
$$
    \beta_j(T-v;\F_2)\le\beta_j(T;\F_2).
$$
As the final complex is $Q$, we obtain $0\le\beta_j(Q)\le\beta_j(Q;\F_2)=0$.
\end{proof}

\section{Gal's conjecture}\label{sec:gamma}

Let $K$ be a flag $\F_2$-homology $(d-1)$-sphere, and fix $1\le r\le d/2$.
To prove Theorem~\ref{thm:gal}, we assemble the cubical cochains of the real moment-angle complexes of all face links of~$K$ into a single complex $B$.
By Corollary~\ref{cor:rz}, a link of dimension $s-1$ can contribute only in degree $s/2$.
To eliminate the contributions below degree $r$, we use one matrix for each $s=0,2,\ldots,2r-2$.
We will show that the dimension of $H^r(B)$ is a positive multiple of~$\gamma_r(K)$.

Put $V=V(K)$, $m=|V|$, $G=G_K$, and let $\cD$ be the Hughes-free division ring of $\F_2G$.
To have enough distinct scalars for the matrices, take a central variable $u$ as in Section~\ref{sec:tor} and put
$$
    k=\F_2((u))\wideand \widehat{\cD}=\cD((u)).
$$
The field $k$ is central in $\widehat{\cD}$, and extension of scalars from $\cD$ to $\widehat{\cD}$ is exact and preserves dimensions.
With coefficients in $\widehat{\cD}$, the cubical cochains of $\RZ_K$ split by type into right $\widehat{\cD}$-vector spaces $C_\sigma$, so that
$$
    C^a=\bigoplus_{\substack{\sigma\in K\\|\sigma|=a}} C_\sigma
    \wideand \dim_{\widehat{\cD}} C_\sigma=2^{m-|\sigma|},
$$
since each choice of signs outside $\sigma$ gives one cube of type $\sigma$.
The coboundary $\delta$ adds one vertex to the type.
For each face $\eta$ put $s_\eta=d-|\eta|$ and let $C^\bullet(\eta)$ be the complex with the restricted coboundary and
$$
    C^j(\eta)=\bigoplus_{\substack{\eta\subseteq\sigma\in K\\|\sigma|-|\eta|=j}} C_\sigma.
$$

\begin{lemma}\label{lem:link-vanishing}
For every $\eta\in K$ we have $H^j(C^\bullet(\eta))=0$ unless $2j=s_\eta$.
\end{lemma}
\begin{proof}
Write $L=\lk_K(\eta)$ and $R=V\setminus(\eta\cup V(L))$.
The slice of $\RZ_K$ defined by $x_v=0$ for $v\in\eta$ is
$$
    \{0\}^\eta\times \RZ_L\times\{-1,1\}^R.
$$
Intersecting each cube of type $\sigma\supseteq\eta$ with the slice gives a cube of dimension $|\sigma|-|\eta|$ and preserves incidences.
The straight segment joining the centers of any two such incident cubes lies in the slice, so the coefficient transports agree.
Thus $C^\bullet(\eta)$ computes the cohomology of the slice with the restricted local system.

Fix a copy $Y$ of $\RZ_L$ in the slice.
Since $K$ is flag, $L$ is full in $K$.
Hence the coordinate projection $\RZ_K\to\RZ_L$ is well defined and restricts to a homeomorphism on $Y$.
Thus the inclusion $Y\hookrightarrow\RZ_K$ induces an injection on fundamental groups.
Identify $\pi_1(Y)$ with its image $H\le G$, and let $\cD_H$ be the division closure of $\F_2H$ in $\cD$.
Since $Y$ has finitely many cubes,
$$
    C^\bullet(Y;\cD_H)\otimes_{\cD_H}\widehat{\cD}\cong C^\bullet(Y;\widehat{\cD}).
$$
Now $L$ is a flag $\F_2$-homology $(s_\eta-1)$-sphere and $H\cong G_L$.
The claim follows from Corollary~\ref{cor:rz} and exactness of scalar extension.
For a facet $\eta$, each copy is a point and $s_\eta=0$.
\end{proof}

Choose distinct $\lambda_v\in k$ for $v\in V$, for instance distinct powers of $u$.
For $0\le b<r$, define $A_b\colon k^V\to k^{m-d+2b}$ by
$$
    A_b e_v=(1,\lambda_v,\ldots,\lambda_v^{m-d+2b-1})^{\mathrm T}.
$$
For each face $\eta$ of $K$, let $A_{b,\eta}$ be the restriction of $A_b$ to $k^{V\setminus\eta}$ and define the complex
$$
    \Lambda_b(\eta)=\left[k^{V\setminus\eta}\xrightarrow{A_{b,\eta}}k^{m-d+2b}\right]
$$
in degrees zero and one.
Since $K$ is not a simplex, $m>d$.
The number of columns of $A_{b,\eta}$ minus the number of rows is $s_\eta-2b$.
Thus $A_{b,\eta}$ is square when $s_\eta=2b$, and in this case it is invertible by the Vandermonde determinant.

Let $\Lambda(\eta)=\bigotimes_{b=0}^{r-1}\Lambda_b(\eta)$ over $k$, with the usual tensor product differential.
Its Euler characteristic is $\chi\Lambda(\eta)=\Phi(s_\eta)$, where
$$
    \Phi(s)=\prod_{b=0}^{r-1}(s-2b).
$$
Deleting a vertex $v$ from $\eta$ gives a cochain map $\Lambda(\eta)\to\Lambda(\eta\setminus\{v\})$.
In each factor the map is the coordinate inclusion in degree zero and the identity in degree one, since both differentials are restrictions of $A_b$.

Place $\Lambda^q(\eta)\otimes_{k}C_\sigma$ in degree $|\sigma|-|\eta|+q$ for every $\eta\subseteq\sigma\in K$, and write
$$
    B^n=\bigoplus_{\substack{\eta\subseteq\sigma\in K,\ q\ge0\\|\sigma|-|\eta|+q=n}}
    \Lambda^q(\eta)\otimes_{k}C_\sigma .
$$
There are three operations, each raising the total degree by one.
The cubical coboundary~$\delta$ enlarges $\sigma$, the sum $\partial$ of the deletion maps shrinks $\eta$, and the differential $d_\Lambda$ of $\Lambda(\eta)$ raises $q$.
The three operations commute pairwise and each squares to zero.
For $\partial$ this holds because the two orders of deleting a pair of vertices give the same map.
Since the characteristic is two, $d_B=\delta+\partial+d_\Lambda$ is a differential.

\begin{lemma}\label{lem:concentration}
We have $H^n(B)=0$ for $n\ne r$.
\end{lemma}
\begin{proof}
We use two finite filtrations.
In each, vanishing in a given degree on all successive quotients implies vanishing in that degree on the whole complex by the long exact sequence.

\emph{Below degree $r$.}
Filter by the subcomplexes with $|\eta|\le a$.
On a successive quotient the deletion maps disappear, so we obtain the direct sum, over $|\eta|=a$, of the tensor products of $C^\bullet(\eta)$ and $\Lambda(\eta)$.
By Lemma~\ref{lem:link-vanishing} and the tensor product formula over $k$, a summand can contribute only when $s_\eta=2j$ is even, and then only in degrees at least $j$.
If $j<r$, the matrix in $\Lambda_j(\eta)$ is square and invertible, so the whole summand is acyclic.
This proves vanishing below $r$.

\emph{Above degree $r$.}
Filter instead by the subcomplexes with $|\sigma|+q\ge a$.
Now only deletion from $\eta$ survives on a successive quotient.
Via the deletion maps, regard each $\Lambda^q(\eta)$ as a subspace of $\Lambda^q(\varnothing)$.
Fix $\sigma$ and $q$ with $|\sigma|+q=a$, and choose a standard basis tensor $t$ of $\Lambda^q(\varnothing)$.
Let $S$ be the set of vertices indexing the degree-zero factors of $t$.
Since there are $r-q$ such factors and vertices may repeat, $|S|\le r-q$.

The tensor $t$ occurs precisely for $\eta\subseteq\sigma\setminus S$, and deletion preserves $t$.
The corresponding summands form the augmented simplicial chain complex of the simplex on $\sigma\setminus S$, tensored with $C_\sigma$.
Here a face $\eta$ of dimension $|\eta|-1$ occurs in total degree $|\sigma|+q-|\eta|$.
If $\sigma\setminus S$ is nonempty, this complex is acyclic.
Otherwise only $\eta=\varnothing$ occurs, in degree
$$
    |\sigma|+q\le |S|+q\le r.
$$
This proves the remaining vanishing.
\end{proof}

\begin{proof}[Proof of Theorem~\ref{thm:gal}]
We have $\gamma_0(K)=1$.
For $1\le r\le d/2$ we compute the Euler characteristic of $B$ using dimensions over $\widehat{\cD}$.
Consider the polynomial $F\in\Q[x]$ given by
$$
    F(x)=\sum_{\sigma\in K}\left(\frac{1-x}{2}\right)^{|\sigma|}x^{d-|\sigma|}.
$$
By the definitions of the $h$- and $\gamma$-polynomials,
$$
    F(x)=\left(\frac{1+x}{2}\right)^d h_K\left(\frac{1-x}{1+x}\right)
        =\gamma_K\left(\frac{1-x^2}{4}\right).
$$
The operator $\theta=x^{-1}\frac{\mathrm d}{\mathrm dx}$ on $\Q[x,x^{-1}]$ satisfies
$\theta^r x^s=\Phi(s)x^{s-2r}$.
Expanding $(1-x)^{|\sigma|}$ gives
$$
    \left(\frac{1-x}{2}\right)^{|\sigma|}x^{d-|\sigma|}
    =\left(-\frac12\right)^{|\sigma|}
    \sum_{\eta\subseteq\sigma}(-1)^{|\eta|}x^{s_\eta}.
$$
Since $\chi\Lambda(\eta)=\Phi(s_\eta)$ and $\dim_{\widehat{\cD}} C_\sigma=2^{m-|\sigma|}$, we obtain
$$
    (\theta^rF)(1)=\sum_{\sigma\in K}\left(-\frac12\right)^{|\sigma|}
    \sum_{\eta\subseteq\sigma}(-1)^{|\eta|}\Phi(s_\eta)
    =2^{-m}\chi_{\widehat{\cD}}(B).
$$
On the other hand, for $y=(1-x^2)/4$ we have $\theta y=-1/2$ and $y(1)=0$.
Hence
$$
    (\theta^rF)(1)=\left(-\frac12\right)^r\gamma_K^{(r)}(0)
                  =\left(-\frac12\right)^r r!\,\gamma_r(K).
$$
By Lemma~\ref{lem:concentration}, $\chi_{\widehat{\cD}}(B)=(-1)^r\dim_{\widehat{\cD}} H^r(B)$.
It follows that
$$
    \gamma_r(K)=\frac{2^{r-m}}{r!}\dim_{\widehat{\cD}} H^r(B)\ge0.
$$
\end{proof}

\section{Common links when \texorpdfstring{$\gamma_2=0$}{gamma2 = 0}}\label{sec:common}

For a flag $\F_2$-homology sphere with $\gamma_2=0$, we study the common neighbors of two nonadjacent vertices.
Proposition~\ref{prop:common} gives conditions under which the missing edges among these neighbors form a matching.
We use this property in Section~\ref{sec:main-proof} to find admissible edges.

The \emph{contraction} $K/e$ identifies the endpoints of an edge $e$.
An edge is \emph{admissible} if it lies in no induced $4$-cycle.
In a flag complex $K$, the contraction of $e=xy$ is flag if and only if $e$ is admissible (see~\cite[proof of Corollary~6.2]{Lutz-Nevo2016}).
Indeed, an induced $4$-cycle through $e$ becomes an unfilled triangle.
Conversely, consider a clique $S\cup\{w\}$ of $K/e$, where $w$ is the new vertex and $w\notin S$.
If $S\subseteq N_K(x)$ or $S\subseteq N_K(y)$, the clique is the image of a face of $K$.
Otherwise choose $a\in S\setminus N_K(y)$ and $b\in S\setminus N_K(x)$.
Then $(x,y,b,a)$ is an induced $4$-cycle.
Thus both thick edges in Figure~\ref{fig:flag-stacked} are admissible at the time of contraction, since each contraction gives a flag sphere.

Let $K$ be a flag $\F_2$-homology $j$-sphere with $j\ge2$.
If $e$ is admissible, then $K/e$ is a flag $\F_2$-homology $j$-sphere~\cite[Lemma~2.1(ii)]{Labbe-Nevo2017} and
\begin{equation}\label{eq:contraction-poly}
    \gamma_K(t)=\gamma_{K/e}(t)+t\,\gamma_{\lk_K(e)}(t)
\end{equation}
by~\cite[Lemma~2.3(ii)]{Labbe-Nevo2017}.

An \emph{$\F_2$-homology $n$-ball} is an $n$-dimensional simplicial complex with the homology of a point in which the link of each nonempty face $\sigma$ has the homology of a point or of an $(n-|\sigma|)$-sphere, all over $\F_2$.
The faces whose links have the homology of a point form its \emph{boundary}, which is required to be an $\F_2$-homology $(n-1)$-sphere.
If two $\F_2$-homology $n$-balls intersect precisely in their common boundary, their union is an $\F_2$-homology $n$-sphere by Mayer--Vietoris, applied also to the links of boundary faces.

Let $E$ be a full $\F_2$-homology $(j-1)$-sphere in $K$.
Deleting $V(E)$ leaves two components~\cite[Lemma~2.1(iv)]{Labbe-Nevo2017}.
Each component together with $E$ induces an $\F_2$-homology $j$-ball with boundary $E$~\cite[Section~2.1]{Labbe-Nevo2017}.
Call these balls the \emph{sides} $D_1,D_2$ of $E$.
Their \emph{interior vertices} are those outside $E$, with no edges between the two interiors.
For new vertices $v_1,v_2$, form the \emph{caps} $K_i=D_i\cup(v_i\join E)$ (cf.~\cite[Section~8.2.1]{Davis-Okun2001}).
By the gluing argument above, each $K_i$ is an $\F_2$-homology $j$-sphere, and it is flag since $E$ is full.
The union of the two caps is also the union of $K$ and $S^0_{\{v_1,v_2\}}\join E$, and in both decompositions the intersection is $E$.
Counting faces gives
$$
    h_{K_1}(t)+h_{K_2}(t)=h_K(t)+(1+t)h_E(t).
$$
Equivalently, $\gamma_{K_1}(t)+\gamma_{K_2}(t)=\gamma_K(t)+\gamma_E(t)$ (cf.~\cite[(3)]{Chudnovsky-Nevo2020}).
Taking the coefficient of $t^2$ gives
\begin{equation}\label{eq:cap}
    \gamma_2(K_1)+\gamma_2(K_2)=\gamma_2(K)+\gamma_2(E).
\end{equation}

Now let $v$ be a vertex of $K$ and take $E=\lk_K(v)$.
Its sides are $\st_K(v)$ and $K-v$.
Gluing two copies of $K-v$ along $E$ gives the \emph{double} $K'$ of $K$ at $v$ (cf.~\cite[Sections~12.1.7 and~12.1.9]{Davis-Okun2001}).
As above, $K'$ is a flag $\F_2$-homology $j$-sphere.
Both caps of $K'$ along $E$ are copies of $K$, so \eqref{eq:cap} gives
\begin{equation}\label{eq:double}
    2\gamma_2(K)=\gamma_2(K')+\gamma_2(\lk_K(v)).
\end{equation}

\begin{lemma}\label{lem:inherit}
Let $K$ be a flag $\F_2$-homology $j$-sphere with $j\ge2$ and $\gamma_2(K)=0$.
Then every face link of $K$ has $\gamma_2=0$.
For every admissible edge $e$ of $K$, we have $\gamma_2(K/e)=0$ and $\lk_K(e)=\cO_{j-2}$.
\end{lemma}
\begin{proof}
Both terms on the right of \eqref{eq:double} are nonnegative by Theorem~\ref{thm:gal} and our convention for low dimensions.
Thus $\gamma_2(\lk_K(v))=0$ for every vertex $v$.
Iterating gives the assertion for every face link $\lk_K(\sigma)$, including $K$ itself for $\sigma=\varnothing$.

For an admissible edge $e$, \eqref{eq:contraction-poly} gives $0=\gamma_2(K/e)+\gamma_1(\lk_K(e))$.
Again both terms are nonnegative, so both vanish.
Set $L=\lk_K(e)$, so $f_0(L)=2j-2$.
As in~\cite[Lemma~2.1.14]{Gal2005}, each vertex of $L$ has at least $2j-4$ neighbors by the nonnegativity of $\gamma_1$ for its link.
It also has a nonneighbor, since a flag complex with a vertex adjacent to all others is a cone.
Thus every vertex has exactly one nonneighbor, so $L=\cO_{j-2}$ by flagness.
\end{proof}

For a flag complex $T$, set
$$
    \kappa(T)=\sum_{\sigma\in T}\left(-\frac12\right)^{|\sigma|},
$$
where the sum includes the empty face.
We have $\kappa(v\join T)=\kappa(T)/2$ and, for an $\F_2$-homology $(d-1)$-sphere $T$, $\kappa(T)=2^{-d}h_T(-1)$.
By the cube count in the introduction and the normalization in Section~\ref{sec:singer},
$$
    \kappa(T)=2^{-f_0(T)}\chi(\RZ_T)=\sum_k(-1)^k\beta_k(T;\F_2).
$$
If $T$ is not a simplex, then $\beta_0(T;\F_2)=0$.
Indeed, two nonadjacent vertices give a pair of generators of $W_T$ whose commutator is nontrivial, as seen by retracting onto their infinite dihedral subgroup.
Thus $G_T$ is nontrivial, so $H^0(\RZ_T;\cD_{G_T})=\cD_{G_T}^{G_T}=0$ by left multiplication, and Lemma~\ref{lem:rank} applies.

\begin{lemma}\label{lem:sign}
Let $M$ be a flag $\F_2$-homology sphere of dimension $i\ge2$ with $\gamma_2(M)=0$.
Then $\kappa(M)=0$, and $\kappa(U)\le0$ for every full subcomplex $U$ of $M$ that has a vertex and is not a simplex.
\end{lemma}
\begin{proof}
We show by induction on $i$ that $\beta_k(U;\F_2)=0$ for every full subcomplex $U$ of $M$ and every $k\ge2$.
For $i=2$ this follows from Corollary~\ref{cor:subcomplex}.
Let $i\ge3$.
We first show that $\beta_2(M;\F_2)=0$.
Corollary~\ref{cor:rz} gives $\beta_k(M;\F_2)=0$ for all $k$ with $2k\ne i+1$, and this includes $k=2$ if $i\ge4$.
If $i=3$, the formula above and Section~\ref{sec:prelim} give
$$
    \beta_2(M;\F_2)=\kappa(M)=2^{-4}h_M(-1)=\gamma_2(M)/16=0.
$$

Delete vertices of $M$ one at a time, passing through $U$ on the way to the complex $\{\varnothing\}$.
When we delete $v$ from the current full subcomplex $T$, its link is full in $\lk_M(v)$, which has $\gamma_2=0$ by Lemma~\ref{lem:inherit}.
By induction $\beta_k(\lk_T(v);\F_2)=0$ for $k\ge2$.
Hence, by~\cite[Lemma~3.2]{Avramidi-Okun-Schreve2026},
$$
    \beta_2(T-v;\F_2)\le\beta_2(T;\F_2)
    \wideand
    \beta_k(T-v;\F_2)=\beta_k(T;\F_2)
$$
for $k\ge3$.
Thus the second Betti number stays zero from the start, and the higher Betti numbers are zero since they vanish at the end.
Finally $\beta_0(M;\F_2)=\beta_1(M;\F_2)=0$ by Corollary~\ref{cor:rz}, so $\kappa(M)=0$.
For a nonsimplex $U$ we have $\kappa(U)=-\beta_1(U;\F_2)\le0$.
\end{proof}

A complex is \emph{pure} if all its facets have the same dimension.
A \emph{ridge} is a face of codimension one in a pure complex.
A \emph{gallery} is a sequence of facets in which consecutive facets share a ridge.
In an $\F_2$-homology sphere any two facets are joined by a gallery.
In dimension zero the two facets share the empty ridge.
In positive dimensions, induction on the vertex links gives a gallery between any two facets containing a common vertex.
Since the graph is connected, we can concatenate such galleries along a path between vertices of the given facets.
We call this property \emph{gallery connectivity}.
In particular, two nested $\F_2$-homology spheres of the same dimension coincide.
Indeed, no gallery in the larger sphere can leave the smaller one, since every ridge of the smaller sphere already lies in two of its facets.

A pair of nonadjacent vertices $a$ and $b$ of a simplicial complex is called a \emph{missing edge}~$ab$.
The missing edges of a complex form a \emph{matching} if no two of them share a vertex.
For a missing edge $ab$ of $K$ we call $B=K[N_K(a)\cap N_K(b)]$ the \emph{common link} of $a$ and $b$.

For a connected graph embedded in a $2$-sphere, a \emph{region} is a component of its complement.
The length of its \emph{boundary walk} counts an edge twice if the walk traverses it twice.

\begin{lemma}\label{lem:common-local}
Let $K$ be a flag $\F_2$-homology $j$-sphere with $j\ge3$ and $\gamma_2(K)=0$.
Let $B$ be the common link of a missing edge $ab$ of $K$, and put $L=\lk_K(a)$.
For a face $\sigma$ of~$B$, possibly empty, with $|\sigma|\le j-3$, put $A=\lk_B(\sigma)$.
If $A$ contains an edge, then $A$ is connected.
If $|\sigma|=j-3$ and $A$ contains a triangle, then every region of the graph of $A$ in~$\lk_L(\sigma)$ has boundary length at most four.
\end{lemma}

\begin{proof}
Put $M=\lk_K(\sigma)$.
Then $M$ is a flag $\F_2$-homology sphere of dimension at least three, and $\gamma_2(M)=0$ by Lemma~\ref{lem:inherit}.
By flagness, $A$ is the common link of $a$ and $b$ in $M$.
The full subcomplex of $M$ on $N_M[a]\cup\{b\}$ is the union of $a\join\lk_M(a)$ and $b\join A$, and these two cones meet in $A$.
It is not a simplex since $ab$ is a missing edge.
By Lemmas~\ref{lem:inherit} and~\ref{lem:sign}, $\kappa(\lk_M(a))=0$.
Applying Lemma~\ref{lem:sign} to the union gives
$$
    0\ge\kappa\bigl(M[N_M[a]\cup\{b\}]\bigr)=\frac12\kappa(\lk_M(a))+\frac12\kappa(A)-\kappa(A)=-\frac12\kappa(A).
$$
Hence $\kappa(A)\ge0$.

If $A$ contains an edge, it is connected.
Indeed, otherwise let $A_1$ be a component containing an edge and $A_2$ the union of all other components.
Both are full in $M$.
A simplex on $s$ vertices has $\kappa=2^{-s}$, so Lemma~\ref{lem:sign} gives $\kappa(A_1)\le1/4$ and $\kappa(A_2)\le1/2$.
Since the empty face is counted only once, we get
$$
    \kappa(A)=\kappa(A_1)+\kappa(A_2)-1\le\frac14+\frac12-1<0,
$$
a contradiction.

Suppose now that $|\sigma|=j-3$ and $A$ contains a triangle.
Every $\F_2$-homology $2$-sphere is a PL~$2$-sphere by the classification of surfaces, since its vertex links are cycles and its Euler characteristic is two.
Thus the connected graph of $A$ is embedded in the $2$-sphere $\lk_L(\sigma)$.
The interiors of the triangles of $A$ are regions of boundary length three.
Let $\ell_1,\ldots,\ell_h$ be the boundary lengths of the remaining regions.
Euler's formula and a count of the two sides of each edge give
$$
    f_0(A)-f_1(A)+f_2(A)+h=2
    \wideand
    3f_2(A)+\sum_{i=1}^h\ell_i=2f_1(A).
$$
Hence
$$
    8\kappa(A)=\sum_{i=1}^h(4-\ell_i).
$$
A boundary walk of length two would force the connected graph to consist of a single edge.
If some $\ell_i=3$, the boundary is a $3$-cycle and spans a triangle of $A$ by flagness.
One side of the cycle is the interior of this triangle and the other is the given region.
By connectivity, $A$ consists of this triangle alone.
Otherwise every $\ell_i$ is at least four, so $\kappa(A)\ge0$ forces every $\ell_i$ to equal four.
\end{proof}

\begin{proposition}\label{prop:common}
Let $K$ be a flag $\F_2$-homology $j$-sphere with $j\ge3$ and $\gamma_2(K)=0$.
Suppose that $K$ is not a suspension and that every full subcomplex of $K$ isomorphic to~$\cO_{j-1}$ is a vertex link.
Let $ab$ be a missing edge of $K$ whose common link $B$ contains a $(j-1)$-face.
Then $B$ is the join of a nonempty simplex and zero or more copies of $S^0$.
In particular, the missing edges of $B$ form a matching.
\end{proposition}

\begin{proof}
Put $L=\lk_K(a)$, so that $B$ is a full subcomplex of $L$.
If $B=L$, then $S^0_{\{a,b\}}\join L$ is an $\F_2$-homology $j$-sphere in $K$, and it equals $K$ by gallery connectivity.
This would make $K$ a suspension, so $B\ne L$.

A ridge $H$ of $L$ is \emph{exposed} if exactly one of the two facets of $L$ containing $H$ lies in $B$.
Since $B$ contains a facet of $L$ and $B\ne L$, an exposed ridge exists by gallery connectivity.
Let $H=\{x_1,\ldots,x_{j-1}\}$ be an exposed ridge.
Let $H\cup\{p\}$ and $H\cup\{q\}$ be the facets of $L$ containing $H$, with $H\cup\{p\}$ in $B$.
Since $B$ is full in $L$ and $H\cup\{q\}$ is not in $B$, we have $q\notin V(B)$.
For each $i$ put $\tau_i=H\setminus\{x_i\}$.
The link $\lk_L(\tau_i)$ is a circle through $x_i$, $p$ and $q$.
Start at $x_i$ and move along this circle toward $q$.
Let $y_i$ be the first vertex of $B$ encountered after $x_i$.
It exists since $p$ is in $B$.

Let $i\ne k$ and put $\sigma=H\setminus\{x_i,x_k\}$.
In the $2$-sphere $\lk_L(\sigma)$ the subcomplex $A=\lk_B(\sigma)$ contains the triangle $x_ix_kp$.
By Lemma~\ref{lem:common-local}, the graph of $A$ is connected and every region has boundary length at most four.
The circle $\lk_L(\tau_i)$ is the link of $x_k$ in $\lk_L(\sigma)$.
Hence $y_i$ is the first neighbor of $x_k$ in $A$ after $x_i$ on the side of $q$.
In the same way $y_k$ is the first neighbor of $x_i$ in $A$ after $x_k$ on the side of $q$.
Thus the boundary walk of the region containing $q$ passes through $y_i$, $x_k$, $x_i$ and $y_k$ in this order.
Its length is at most four, so $y_i$ and $y_k$ are adjacent if they are distinct.

Each $y_i$ is adjacent to every vertex of $\tau_i$.
If $y_i$ is adjacent to $x_i$, then $H\cup\{y_i\}$ is a facet of $B$ by flagness, and so $y_i=p$.
Conversely $p$ is adjacent to $x_i$.
If $y_i=y_k$ for some $i\ne k$, then $y_i$ is adjacent to every vertex of $\tau_i\cup\tau_k=H$, and so $y_i=p$.
Hence the missing edges of $B$ on the vertex set $H\cup\{y_1,\ldots,y_{j-1}\}$ are exactly the pairs $x_iy_i$ with $y_i\ne p$, and these pairs are disjoint.
If some $y_i$ equals $p$, then $p$ is adjacent to every other vertex in this set.
Suppose that no $y_i$ equals $p$.
Then the full subcomplex of $B$ on this vertex set is an octahedral $(j-2)$-sphere.
Its join with $S^0_{\{a,b\}}$ is a full subcomplex of $K$ isomorphic to~$\cO_{j-1}$.
By hypothesis this is the link of a vertex $w$.
The vertex $w$ lies in $B$ and is adjacent to every vertex of $H$, so $w=p$.
In both cases the full subcomplex
$$
    F_H=B[H\cup\{p,y_1,\ldots,y_{j-1}\}]
$$
is the join of a simplex containing $p$ and one copy of $S^0$ for each missing edge $x_iy_i$ with $y_i\ne p$.
Thus $F_H$ is a $(j-1)$-ball, and $p$ is adjacent to every other vertex of $F_H$.
The ridge~$H$ lies in only one facet of $F_H$, so $H$ is a facet of $\partial F_H$.

We claim that
\begin{equation}\label{eq:local-ridge}
    \lk_{F_H}(\tau_i)=\lk_B(\tau_i)
\end{equation}
for $1\le i\le j-1$.
The circle $\lk_L(\tau_i)$ is the union of two arcs from $x_i$ to $y_i$.
By the choice of $y_i$, the arc through $q$ has no vertex of $B$ other than its ends.
If $y_i=p$, the other arc is the edge $x_ip$.
If $y_i\ne p$, the other arc is the path $x_ipy_i$, since $p$ is adjacent to $y_i$.
In both cases $\lk_B(\tau_i)$ is the arc avoiding $q$, and this arc lies in $F_H$.
This proves the claim.

It follows that for every exposed ridge $H$,
$$
    V(F_H)=H\cup\{v\in V(B)\setminus H: |H\setminus N_B(v)|\le1\}.
$$
Indeed, each vertex of $F_H$ outside $H$ has at most one nonneighbor in $H$ since the missing edges of $F_H$ form a matching.
Conversely, a vertex of $B$ outside $H$ adjacent to all but at most one vertex of $H$ lies in $\lk_B(\tau_i)$ for some $i$ by flagness, and hence in $F_H$ by~\eqref{eq:local-ridge}.

Fix an exposed ridge $H$ and put $F=F_H$.
Let $H'$ be a facet of $\partial F$ that meets $H$ in a $(j-3)$-face $\tau$.
Then $\tau=\tau_i$ for some $i$, and \eqref{eq:local-ridge} shows that $\lk_B(\tau)=\lk_F(\tau)$ is a path.
The ends of this path are the two vertices of $(H\cup H')\setminus\tau$.
The end in $H'$ lies on only one edge of the path, so only one facet of $B$ contains $H'$.
Hence $H'$ is an exposed ridge.
Since $H'\subseteq V(F_H)$ and the missing edges of $F_H$ form a matching, the description above gives $V(F_H)\subseteq V(F_{H'})$.
In particular $H\subseteq V(F_{H'})$, so the reverse inclusion follows by symmetry.
Both complexes are full in $B$, and hence $F_H=F_{H'}$.

Since $\partial F$ is a $(j-2)$-sphere, we can reach every facet of $\partial F$ by a gallery starting at $H$.
Repeating the argument along such galleries gives $\lk_F(\tau)=\lk_B(\tau)$ for every $(j-3)$-face $\tau$ of $\partial F$.
If $\tau$ is a $(j-3)$-face of $F$ not in $\partial F$, then $\lk_F(\tau)$ is a circle.
It is then all of $\lk_L(\tau)$, and so it equals $\lk_B(\tau)$.

We now show that $\lk_F(\sigma)=\lk_B(\sigma)$ for every face $\sigma$ of $F$ with $|\sigma|\le j-2$, by descending induction on $|\sigma|$.
We have just done this for $|\sigma|=j-2$.
Let $|\sigma|\le j-3$.
The link $\lk_B(\sigma)$ contains an edge of $\lk_F(\sigma)$, so it is connected by Lemma~\ref{lem:common-local}.
For each vertex $v$ of $\lk_F(\sigma)$, the equality at $\sigma\cup\{v\}$ shows that every edge of $\lk_B(\sigma)$ at $v$ lies in $\lk_F(\sigma)$.
Since $\lk_B(\sigma)$ is connected, it has no vertex outside $\lk_F(\sigma)$.
Both links are full subcomplexes of $B$, so they are equal.
For $\sigma=\varnothing$ this gives $B=F$.
\end{proof}

\section{The Lutz--Nevo conjecture}\label{sec:main-proof}

The key step in proving Theorem~\ref{thm:main} is to find an admissible edge.
In Proposition~\ref{prop:avoid} we show that such an edge can be chosen disjoint from any prescribed clique.

Call $(K,Q)$ a counterexample if $K$ is a nonoctahedral flag $\F_2$-homology $j$-sphere with $j\ge2$ and $\gamma_2(K)=0$, and $Q$ is a clique meeting every admissible edge of $K$.
For the next four lemmas, suppose a counterexample exists and let $(\cK,Q)$ be one minimizing first $j$ and then $f_0(\cK)$.
If $Q'$ is a clique containing $Q$, then $(\cK,Q')$ is also a counterexample.
We therefore take $Q$ to be the vertex set of a facet of $\cK$.

\begin{lemma}\label{lem:equator}
Every full subcomplex of $\cK$ isomorphic to $\cO_{j-1}$ is a vertex link.
\end{lemma}
\begin{proof}
Let $E$ be a full subcomplex of $\cK$ isomorphic to $\cO_{j-1}$.
Let $D_1$ and $D_2$ be its sides and let $K_1$ and $K_2$ be the caps.
If a side has only one interior vertex $v$, then every facet of $E$ extends to a facet of that side by adjoining $v$.
Thus the side is the cone $v\join E$ and $E=\lk_{\cK}(v)$.
Suppose that each side has at least two interior vertices.
Since $Q$ is a clique, it cannot contain interior vertices of both sides.
We may assume that no interior vertex of $D_1$ lies in $Q$.
Since $\gamma_2(E)=0$, \eqref{eq:cap} gives $\gamma_2(K_1)+\gamma_2(K_2)=0$.
Both terms are nonnegative by Theorem~\ref{thm:gal} and our convention for low dimensions, so $\gamma_2(K_1)=0$.
The cap $K_1$ has fewer vertices than $\cK$ since $D_2$ has at least two interior vertices.
It is nonoctahedral since $v_1$ has at least two nonneighbors in $K_1$.
The set $(Q\cap V(E))\cup\{v_1\}$ is a clique of $K_1$.
By the minimality of $\cK$ there is an admissible edge $xy$ of $K_1$ disjoint from this clique.
The edge $xy$ lies in $D_1$, and it is disjoint from $Q$ since every vertex of $Q$ in $D_1$ lies in $E$.
Every edge of $E$ lies in an induced $4$-cycle of $E$, and $E$ is full in $K_1$.
Hence $xy$ is not an edge of $E$, and we may assume that $x$ is an interior vertex of $D_1$.

We claim that $xy$ is admissible in $\cK$.
Suppose that $xy$ lies in an induced $4$-cycle $(x,y,z,u)$ of $\cK$.
This cycle does not lie in $D_1$, since $D_1$ is full in $K_1$ and $xy$ is admissible in $K_1$.
The neighbors $y$ and $u$ of $x$ lie in $D_1$, so $z$ is an interior vertex of $D_2$.
Then $y$ and $u$ are also neighbors of $z$, so they lie in $E$.
Replacing $z$ by $v_1$ gives an induced $4$-cycle $(x,y,v_1,u)$ of $K_1$, which is impossible.
Thus $xy$ is an admissible edge of $\cK$ disjoint from $Q$, contrary to the choice of $(\cK,Q)$.
\end{proof}

\begin{lemma}\label{lem:base}
    We have $j\ge3$, and $\cK$ is not a suspension.
\end{lemma}
\begin{proof}
    Suppose first that $j=2$, so $Q$ is the vertex set of a triangle.
    Every vertex link is an induced cycle of length at least four.
    Suppose that a vertex $x$ outside $Q$ has degree four, and write $\lk_{\cK}(x)=(a_1,a_2,a_3,a_4)$ in cyclic order.
    Each opposite pair has a vertex outside the clique $Q$, so we may take $a_1,a_2\notin Q$.
    For $i=1,2$, the edge $xa_i$ is disjoint from $Q$ and hence lies in an induced $4$-cycle.
    Since $a_{i+2}$ is the only other neighbor of $x$ not adjacent to $a_i$, this cycle has the form $(x,a_i,w_i,a_{i+2})$ with $w_i$ outside $\st_{\cK}(x)$.
    
    By Lemma~\ref{lem:equator}, the cycle $(x,a_1,w_1,a_3)$ is $\lk_{\cK}(q)$ for some vertex $q$.
    As $q$ is adjacent to $x$ and does not lie on this cycle, $q\in\{a_2,a_4\}$.
    The second cycle shows that $w_2$ is adjacent to $q$, whose only neighbor outside $\st_{\cK}(x)$ is $w_1$.
    Hence $w_1=w_2$, and by flagness $S^0_{\{x,w_1\}}\join\lk_{\cK}(x)$ is an octahedral $2$-sphere in $\cK$.
    It equals $\cK$ by gallery connectivity, a contradiction.
    Thus every vertex outside $Q$ has degree at least five.
    
    Let $v$ be a vertex outside $Q$.
    By flagness $v$ has at most two neighbors in $Q$.
    Let $w$ be a neighbor of $v$ outside $Q$.
    The edge $vw$ lies in an induced $4$-cycle, and this cycle is $\lk_{\cK}(q)$ for some vertex $q$ by Lemma~\ref{lem:equator}.
    The vertex $q$ has degree four, so $q\in Q$, and $q$ is adjacent to $v$.
    The $4$-cycle $\lk_{\cK}(q)$ contains the two other vertices of $Q$, and these two vertices are adjacent.
    Hence $w$ is the only neighbor of $v$ in $\lk_{\cK}(q)$ outside $Q$.
    It follows that $v$ has at most two neighbors outside $Q$, at most one for each neighbor of $v$ in $Q$.
    Thus $v$ has degree at most four, a contradiction.
    
    Finally suppose that $\cK=S^0\join L$ with $j\ge3$.
    Then $L$ is nonoctahedral and $\gamma_2(L)=\gamma_2(\cK)=0$.
    By the minimality of $j$ there is an admissible edge $xy$ of $L$ disjoint from $Q\cap V(L)$.
    An induced $4$-cycle of $\cK$ through $xy$ cannot contain a suspension vertex, since such a vertex is adjacent to both $x$ and $y$.
    Hence $xy$ is admissible in $\cK$, and it is disjoint from $Q$, a contradiction.
\end{proof}

By Lemmas~\ref{lem:equator} and~\ref{lem:base}, $\cK$ satisfies the hypotheses of Proposition~\ref{prop:common}.
We use the matching property to bound the number of vertices in a nonoctahedral face link of $\cK$.
Here and below we include $\cK=\lk_{\cK}(\varnothing)$ among its face links.

\begin{lemma}\label{lem:oct}
    Let $M$ be a nonoctahedral $i$-dimensional face link of $\cK$, where $i\ge2$, and let $x$ be a vertex of $M$ whose link $E$ in $M$ is octahedral.
    Then no vertex of $M$ outside $\st_M(x)$ is adjacent to both vertices of an opposite pair of $E$.
    In particular every edge of $M$ at $x$ is admissible in $M$, and
    $$
        f_0(M)\ge 2i+1+2^i.
    $$
\end{lemma}
\begin{proof}
    Let $M=\lk_{\cK}(\sigma)$.
    Suppose that a vertex $y$ of $M$ outside $\st_M(x)$ is adjacent to both vertices of an opposite pair $\{a,b\}$ of $E$.
    The common link of $a$ and $b$ in $\cK$ contains $y$.
    It also contains the $(j-1)$-face consisting of $\sigma$, $x$ and one vertex from each of the other opposite pairs of $E$.
    Every vertex of $E$ other than $a$ and $b$ also belongs to this common link.
    Since $xy$ is a missing edge, Proposition~\ref{prop:common} shows that $y$ is adjacent to every vertex of~$E$.
    Then $S^0_{\{x,y\}}\join E$ is an $\F_2$-homology $i$-sphere in $M$.
    It equals $M$ by gallery connectivity, and so $M$ is octahedral, a contradiction.
    An induced $4$-cycle through an edge at $x$ would have the form $(x,a,y,b)$ for such $a$, $b$ and $y$.
    Hence every edge of $M$ at $x$ is admissible in $M$.
    
    Each facet $\eta$ of $E$ lies in two facets of $M$, namely $\eta\cup\{x\}$ and $\eta\cup\{y_\eta\}$ for a vertex $y_\eta\ne x$.
    Every vertex of $E$ outside $\eta$ is opposite to a vertex of $\eta$, so it is not adjacent to all of $\eta$.
    Hence $y_\eta$ is not in $E$, and so it lies outside $\st_M(x)$.
    Two different facets of $E$ together contain an opposite pair.
    By the first part, the vertices $y_\eta$ for the $2^i$ facets $\eta$ of $E$ are distinct.
    Counting them together with $x$ and the $2i$ vertices of $E$ gives the bound.
\end{proof}

\begin{lemma}\label{lem:size}
    Let $M$ be a nonoctahedral $i$-dimensional face link of $\cK$, where $i\ge2$.
    Then $f_0(M)\ge4i+1$, with equality possible only if $i=2$.
\end{lemma}
\begin{proof}
    Put $n=f_0(M)$.
    Since $\gamma_2(M)=0$ by Lemma~\ref{lem:inherit}, \eqref{eq:gamma} with $d=i+1$ shows that the average degree of $M$ is
    \begin{equation}\label{eq:average}
        \frac{2f_1(M)}{n}=4i-2-\frac{4(i^2-1)}n.
    \end{equation}
    
    We proceed by induction on $i$.
    Suppose $n\le4i+1$.
    Since $4(i^2-1)>4i+1$ for $i\ge2$, the average degree is less than $4i-3$.
    Choose a vertex $x$ of degree at most $4i-4$.
    If $i=2$, its link is a cycle of length four.
    If $i\ge3$ and $\lk_M(x)$ were nonoctahedral, induction would give $\deg_M x\ge4(i-1)+1=4i-3$.
    Thus in either case $\lk_M(x)$ is octahedral.
    Lemma~\ref{lem:oct} gives
    $$
        n\ge2i+1+2^i\ge4i+1,
    $$
    where the last inequality is strict for $i\ge3$.
    Hence $n=4i+1$ and $i=2$.
\end{proof}

\begin{proposition}\label{prop:avoid}
    Let $K$ be a nonoctahedral flag $\F_2$-homology $j$-sphere with $j\ge2$ and $\gamma_2(K)=0$.
    For every clique $Q$ of $K$ there is an admissible edge disjoint from $Q$.
\end{proposition}
\begin{proof}
    Suppose the assertion fails and let $(\cK,Q)$ be a minimal counterexample as above.
    By Lemma~\ref{lem:base} we have $j\ge3$.
    Every vertex $v$ outside $Q$ has a nonoctahedral link.
    Indeed, if $\lk_{\cK}(v)$ were octahedral, at least one vertex $a$ of each opposite pair would lie outside the clique $Q$.
    Lemma~\ref{lem:oct} applied to $\cK$ would then give an admissible edge $va$ disjoint from $Q$.
    
    Put $N[Q]=\bigcup_{q\in Q}N_{\cK}[q]$.
    Applying \eqref{eq:average} to $\cK$ gives
    $$
        \sum_{v\in V(\cK)}(4j-2-\deg v)=4(j^2-1).
    $$
    By Lemma~\ref{lem:size} applied to the vertex links, every vertex outside $Q$ has degree at least $4(j-1)+1=4j-3$, with equality possible only if $j=3$.
    Suppose every vertex outside~$N[Q]$ has degree at least $4j-2$.
    Only vertices of $N[Q]$ can then contribute positively to the sum, and each vertex of $N[Q]\setminus Q$ contributes at most one.
    Since each $q\in Q$ has exactly $j$ neighbors in $Q$, we obtain
    \begin{align*}
        4(j^2-1)
        &\le \sum_{q\in Q}(4j-2-\deg q)+|N[Q]\setminus Q|\\
        &\le \sum_{q\in Q}(4j-2-\deg q)+\sum_{q\in Q}(\deg q-j)
         =(j+1)(3j-2).
    \end{align*}
    This is impossible since $4(j-1)>3j-2$ for $j\ge3$.
    Thus some vertex $v$ outside $N[Q]$ has degree $4j-3$, forcing $j=3$ and $\deg v=9$.
    
    Put $L=\lk_{\cK}(v)$.
    Since $L$ misses $Q$, every edge at $v$ lies in an induced $4$-cycle of $\cK$.
    
    Let $X$ be the set of degree-four vertices of $L$.
    Suppose $x,y\in X$ are adjacent, with common neighbors $c,c'$ in $L$.
    In the $4$-cycle $\lk_L(y)$, the vertex opposite $x$ lies outside~$\st_L(x)$ and is adjacent to both $c$ and $c'$.
    But $c,c'$ are opposite in $\lk_L(x)$, contradicting Lemma~\ref{lem:oct} for the nonoctahedral sphere $L$.
    Thus $X$ is independent.
    
    Since the flag $2$-sphere $L$ has $9$ vertices, $21$ edges and $14$ triangles, $\sum_{x\in V(L)}(5-\deg_L x)=3$.
    Every vertex of $L$ has degree at least four, so $|X|\ge3$.
    Each vertex of $X$ lies in four triangles, and no triangle contains two vertices of $X$, so $4|X|\le14$.
    Thus $|X|=3$, and the other six vertices of $L$ have degree five.
    The link of each of the six vertices is a $5$-cycle and contains at most two vertices of $X$.
    Since the twelve edges from $X$ go to these six vertices, each is adjacent to exactly two vertices of $X$.
    
    We claim that two nonadjacent vertices $a$ and $b$ of $L$ outside $X$ have no common neighbor outside $N_{\cK}[v]$.
    Each of $a$ and $b$ is adjacent to two of the three vertices of $X$, so they have a common neighbor $x\in X$.
    Then $a$ and $b$ are opposite in the $4$-cycle $\lk_L(x)$.
    Let $c$ be one of the two other vertices of $\lk_L(x)$.
    The common link of $a$ and $b$ in $\cK$ contains the triangle $vxc$.
    Suppose that it also contains a vertex $z$ outside $N_{\cK}[v]$.
    Since $vz$ is a missing edge, Proposition~\ref{prop:common} shows that $z$ is adjacent to $x$.
    In the flag $2$-sphere $\lk_{\cK}(x)$ the vertex $v$ has the octahedral link $\lk_L(x)$.
    The vertex $z$ lies in $\lk_{\cK}(x)$ outside the star of $v$ and is adjacent to the opposite pair $a$ and $b$.
    The link $\lk_{\cK}(x)$ is nonoctahedral since $x$ is outside~$Q$, so this contradicts Lemma~\ref{lem:oct}.
    This proves the claim.
    
    Exactly twelve of the fourteen triangles of $L$ meet $X$.
    Choose a triangle $\sigma$ disjoint from $X$ and, for each $c\in\sigma$, let $m_c$ be its unique nonneighbor in $X$.
    No vertex of $X$ is adjacent to all three vertices of $\sigma$, since $L$ is flag and two-dimensional.
    Thus $c\mapsto m_c$ is a surjection from $\sigma$ onto $X$ and hence a bijection.
    
    Write $\lk_{\cK}(\sigma)=S^0_{\{v,u\}}$, so $vu$ is a missing edge by flagness.
    We show that $u$ is adjacent to every vertex of $X$.
    Fix $c\in\sigma$ and choose an induced $4$-cycle $(v,c,z,m)$ in $\cK$.
    Then $m$ is a vertex of $L$ not adjacent to $c$, and $z$ is a common neighbor of $c$ and $m$ outside $N_{\cK}[v]$.
    By the claim $m$ lies in $X$, so $m=m_c$.
    Each $c'\in\sigma\setminus\{c\}$ is adjacent to $m_c$ because $m_{c'}\ne m_c$.
    Thus the common link of $c$ and $m_c$ contains $z$ and the triangle $\{v\}\cup(\sigma\setminus\{c\})$.
    Since $vz$ is a missing edge, Proposition~\ref{prop:common} shows that $z$ is adjacent to both vertices of $\sigma\setminus\{c\}$.
    By flagness $z\in\lk_{\cK}(\sigma)$, so $z=u$ and $u$ is adjacent to $m_c$.
    
    The common link of $v$ and $u$ therefore contains the triangle $\sigma$ and all of $X$.
    Since $X$ is an independent set of size three, the missing edges of this common link do not form a matching, contrary to Proposition~\ref{prop:common}.
\end{proof}

\begin{proof}[Proof of Theorem~\ref{thm:main}]
    Let $K$ be a flag $\F_2$-homology $j$-sphere with $j=d-1\ge3$.
    If $K$ is flag-stacked, then $\gamma_2(K)=0$ by \eqref{eq:contraction-poly}, since the octahedral sphere has $\gamma$-polynomial $1$.
    
    Conversely, suppose $\gamma_2(K)=0$.
    We induct first on $j$ and then on the number of vertices.
    By Lemma~\ref{lem:inherit}, every vertex link has $\gamma_2=0$.
    Each is a PL~sphere by the classification of surfaces if $j=3$ and by induction if $j>3$.
    Thus $K$ is a closed PL~manifold.
    We may assume $K$ is nonoctahedral.
    Apply Proposition~\ref{prop:avoid} with $Q=\varnothing$ to obtain an admissible edge $e=xy$ of $K$.
    By Lemma~\ref{lem:inherit}, $\lk_K(e)=\cO_{j-2}$ and $K/e$ is a flag $\F_2$-homology $j$-sphere with $\gamma_2(K/e)=0$.
    By induction $K/e$ is flag-stacked.
    Flagness gives the link condition $\lk_K(x)\cap\lk_K(y)=\lk_K(e)$, so $K$ and $K/e$ are PL~homeomorphic~\cite[Theorem~1.4]{Nevo2007}.
    Hence $K$ is a PL~sphere, and prepending the contraction of $e$ to a reduction of $K/e$ shows that $K$ is flag-stacked.
\end{proof}

By Lemma~\ref{lem:inherit} and Proposition~\ref{prop:avoid}, if $K$ is a flag $\F_2$-homology sphere of dimension at least two with $\gamma_2(K)=0$, then every maximal sequence of admissible edge contractions starting from $K$ ends at the octahedral sphere.

\medskip

\noindent\textbf{Statement on the Use of AI.}
The author used AI to develop and check the mathematical arguments and to draft and revise the text.
The author takes full responsibility for the entire manuscript.

%\bibliographystyle{plain}
%\bibliography{../reference2026}

\end{document}